\documentclass[12 pt]{article}
\usepackage{graphicx}
\usepackage[a4paper, total={7 in, 9 in}]{geometry}
\usepackage{amsfonts}
\usepackage{pdfpages}
\usepackage{mathtools}
\usepackage{blindtext}
\usepackage{amsthm}
\usepackage{amsmath}
\usepackage{amssymb}
\usepackage{amsfonts}
\usepackage{mathrsfs}
\usepackage{ulem}
\usepackage{lipsum}
\usepackage{titlesec}
\usepackage[nottoc]{tocbibind}
\usepackage[english]{babel}
\usepackage{enumerate}
\usepackage{xcolor}
\usepackage[colorlinks=true, allcolors=blue]{hyperref}
\usepackage[nameinlink]{cleveref}
\usepackage[shortlabels]{enumitem}
\usepackage{todonotes}

\newtheorem{theorem}{Theorem}[section]
\newtheorem{claim}[theorem]{Claim}
\newtheorem{lemma}[theorem]{Lemma}
\newtheorem{fact}[theorem]{Fact}
\newtheorem*{lemma*}{Lemma}
\newtheorem*{theorem*}{Theorem}
\newtheorem*{corollary*}{Corollary}
\newtheorem*{question*}{Question}
\newtheorem{corollary}[theorem]{Corollary}

\newtheorem{observation}[theorem]{Observation}
\crefname{observation}{observation}{observations}
\crefname{claim}{claim}{Claims}
\Crefname{fact}{Fact}{facts}
\newcommand{\littletaller}{\mathchoice{\vphantom{\big|}}{}{}{}}
\DeclareMathOperator*{\argmax}{argmax}
\newcommand\restr[2]{{
  \left.\kern-\nulldelimiterspace
  #1 
  \littletaller
  \right|_{#2}
  }}

\title{Effective Resistance in Random Hierarchical Networks}

\author{Ido Galis
\thanks{Einstein Institute of Mathematics, Hebrew University of Jerusalem, Jerusalem, Israel.
Email: \texttt{ido.galis@mail.huji.ac.il}.}
\and Ori Gurel-Gurevich
\thanks{Einstein Institute of Mathematics, Hebrew University of Jerusalem, Jerusalem, Israel.
Email: \texttt{ori.gurel-gurevich@mail.huji.ac.il}.}
\and Yuval Peled
\thanks{Einstein Institute of Mathematics, Hebrew University of Jerusalem, Jerusalem, Israel.
Email: \texttt{yuval.peled@mail.huji.ac.il}.}
}

\date{}
\begin{document}
\maketitle

\begin{abstract}

We define and explore the notion of Random Hierarchical Networks (RHN), which are a generalization of Hambly and Jordan's Series-Parallel graph \cite{series-parallel,jordan2003renormalisation}. A RHN is a random sequence of graphs, where at each step we either replace or add to each edge of the graph an IID copy of some random doubly rooted graph. We prove general conditions for the sequence of effective resistances to tend to 0 or $\infty$ and study the behavior of some natural RHNs. 

\end{abstract}

\tableofcontents

\newpage

\section{Introduction and Outline of the paper}

We study random hierarchical networks generated by repeated
edge replacement or parallel attachment. Our main question is
how the distribution of the attached graph determines the
limiting effective resistance between the initial vertices.
We establish general criteria and apply them to generalized
series-parallel and triangle-stacking models.

\subsection*{Outline of the paper}

\Cref{Preliminaries} introduces the electrical-network notation
and variational principles used throughout the paper.
\Cref{Models} begins with the classical series-parallel model
and its known results, then introduces two types of Random
Hierarchical Networks, both starting from a single edge.
In the \textit{replacement model}, $G_n$, each edge is replaced
at every step by an independent copy of a random doubly rooted
graph $\mathcal{G}=(G,a,z)$. In the \textit{cumulative model},
$\widehat{G}_n$, each edge is retained, and an independent copy
of $\mathcal{G}$ is attached in parallel to each edge created
at the preceding step.

Write $R_n$ and $\widehat{R}_n$ for the effective resistances
between the initial vertices in the two models, and set
$C_n:=1/R_n$. Since the cumulative model only adds edges,
$\widehat{R}_n$ decreases to a limit $\widehat{R}_\infty$.
We first establish the following bounds for the replacement model.

\begin{lemma}\label[lemma]{exponential_bound_resistance_conductance}
    The following holds for all $n$
    \begin{enumerate}
        \item $\mathbb{E}[C_n] \leq \mathbb{E}[C_1]^n$
        \item $\mathbb{E}\left[R_n\right] \leq \mathbb{E}\left[R_1\right]^n$
    \end{enumerate}

\end{lemma}

The next theorem gives a condition on the replacement model
that ensures positive limiting resistance in the corresponding
cumulative model: if the expected conductance after one
replacement step is less than one, then
$\widehat{R}_\infty>0$ almost surely.

\begin{theorem}\label[theorem]{conductance}
    If $\mathbb{E}\left[C_1\right] < 1$ then $\widehat{R}_\infty > 0$ almost surely
\end{theorem}

In \Cref{path replacement}, we obtain another sufficient
condition for $\widehat{R}_\infty>0$ with positive probability.
Call $\mathcal{G}=(G,a,z)$ \textit{proper} if $G$ is connected
and $a\neq z$, and let $B(\mathcal{G})$ count the edges of $G$
whose removal disconnects $a$ from $z$. The condition is
expressed in terms of the expected number of these bridges.

\begin{theorem}\label[theorem]{bridges}
    Assume $\mathcal{G}=(G,a,z)$ is a proper random doubly rooted graph such that $\mathbb{E}\left[B(\mathcal{G})\right] > 1$, then 
    $$\mathbb{P}\left(\widehat{R}_\infty(\mathcal{G}) > 0\right) > 0$$
\end{theorem}

In \Cref{series parallel}, we study the generalized series-parallel
model: independently, each edge is replaced by $k$ edges in
series with probability $p$, or by $m$ edges in parallel with
probability $1-p$. Writing $R_n(p,k,m)$ for its effective
resistance, we determine the probabilities of convergence
to $0$ and to $\infty$ whenever $k,m\geq 2$ and
$\max\{k,m\}\geq 3$.

\begin{theorem}\label[theorem]{main}
 Let $m,k\geq 2$ be such that $\max\{m,k\}\geq 3$, then $R_n(p,k,m)$ converges to $0$ or $\infty$ almost surely and:
 
$$\mathbb{P}\left(R_n(p,k,m)\xrightarrow[n\rightarrow\infty]{}\infty \right) =\begin{cases}
0, \quad p\leq\frac{1}{k} \\[10pt]
x_0(p,k,m), \quad \frac{1}{k}< p < \frac{m-1}{m}\\[10pt]
1, \quad p\geq \frac{m-1}{m}
\end{cases}$$ 
\\
where $x_0(p,k,m)$ is the unique solution to $x = p(1-(1-x)^k) + (1-p)x^m$ in $(0,1)$ for 
$p\in \left(\frac{1}{k},\frac{m-1}{m}\right)$.
\end{theorem}

Finally, \Cref{triangle stacking} studies a cumulative
triangle-stacking model related to the model in
\cite{linial2016phase}. Starting from a single edge, we attach
an independent number $Y$ of parallel paths of length two
to each newly created edge, where $Y$ takes values in
$\mathbb{N}$. We characterize the probability that the limiting
resistance is positive through the following maximization
formula, and then apply it to two-valued distributions of $Y$.

\begin{theorem}\label{argmax}
Let $X$ be a R.V such that $Y+1$ is its size bias, then
$$\mathbb{P}\left(\widehat{R}_\infty > 0\right) \in \argmax_{a\in [0,1]}f_X(a)$$
where 
$f_X(a) = \mathbb{E}\left[(2a-a^2)^X\right]-\mathbb{E}[X]\cdot\left(\frac{1}{3}a^3+a^2(1-a)\right)$.
\end{theorem}

\section{Preliminaries}\label{Preliminaries}

We recall the electrical-network notation and principles used
below. For background and proofs, see Lyons and Peres,
\textit{Probability on Trees and Networks}
\cite{Lyons_Peres_2017}.

Let $(G,a,z)$ be a finite connected undirected multigraph with
distinct roots $a,z$, edge resistances $r(e)>0$, and conductances
$c(e):=1/r(e)$. Let $\vec{E}$ contain both orientations of each
edge, and let $E$ contain one chosen orientation per edge.
For an oriented edge $e$, write $e^-$ and $e^+$ for its initial
and terminal vertices, and $-e$ for its reverse.
\newline A \textit{flow} from $a$ to $z$ is an antisymmetric function
$\theta:\vec{E}\to\mathbb{R}$ satisfying
\[
\sum_{e^-=x}\theta(e)=0
\qquad (x\notin\{a,z\}).
\]
Its strength is $\sum_{e^-=a}\theta(e)$; a flow of strength
one is a \textit{unit flow}. Its energy is
\[
\mathscr{E}(\theta):=\sum_{e\in E}r(e)\theta(e)^2.
\]

A \textit{voltage} is a function harmonic at every vertex
outside $\{a,z\}$ with respect to the conductances.
The \textit{unit voltage} $v$ is uniquely determined by
$v(a)=0$ and $v(z)=1$. With this boundary convention, its
associated current is
$i_v(e):=c(e)(v(e^+)-v(e^-))$.
The strength of $i_v$ is the effective conductance
$\mathcal{C}(a\leftrightarrow z;G)$, and the effective resistance
is $\mathcal{R}(a\leftrightarrow z;G):=
1/\mathcal{C}(a\leftrightarrow z;G)$.
The \textit{unit current} is
$i_v/\mathcal{C}(a\leftrightarrow z;G)$.
For any $F:V(G)\to\mathbb{R}$, define its power by
\[
E(F):=\sum_{e\in E}c(e)
\bigl(F(e^+)-F(e^-)\bigr)^2.
\]

\textit{Thomson's principle} and \textit{Dirichlet's principle},
respectively, give
\[
\begin{aligned}
\mathcal{R}(a\leftrightarrow z;G)
&=\min_{\theta\text{ a unit flow from }a\text{ to }z}
\mathscr{E}(\theta),\\
\mathcal{C}(a\leftrightarrow z;G)
&=\min_{\substack{F:V(G)\to\mathbb{R}\\F(a)=0,\;F(z)=1}}E(F).
\end{aligned}
\]
The minimizers are the unit current and the unit voltage,
respectively.

Finally, the \textit{monotonicity principle} states that
increasing edge resistances cannot decrease effective resistance:
if $r(e)\leq r'(e)$ for every edge, then
\[
\mathcal{R}_r(a\leftrightarrow z;G)
\leq \mathcal{R}_{r'}(a\leftrightarrow z;G),
\]
where the subscript specifies the resistance assignment.

\section{RHNs: Definitions and Basic Results}\label{Models}

\subsection*{The series-parallel graph}

The classical random series-parallel graph provides a motivating
example for the models introduced in this section. Introduced
by Hambly and Jordan \cite{series-parallel}, it is constructed
from a single edge by independently replacing each edge at
every step with two edges in series with probability $p$,
or two edges in parallel with probability $1-p$.
All edges have unit resistance. Let $R_n$ denote the effective
resistance between the two initial vertices after $n$ steps.

\begin{theorem*}[Hambly and Jordan, 2004 \cite{series-parallel}]
If $p<\frac12$, then $R_n\to 0$ almost surely.
If $p>\frac12$, then $R_n\to\infty$ almost surely.
\end{theorem*}

For the critical case $p=\frac12$, Hambly and Jordan conjectured
that $R_n$ converges almost surely to an extended-valued random
variable $L$ satisfying
\[
\mathbb{P}(L=0)=\mathbb{P}(L=\infty)=\frac12.
\]
The full conjecture remains open. The following subsequential
result was proved by Ori Gurel-Gurevich and Nadav Jacobs in 2024.

\begin{theorem*}[Gurel-Gurevich and Jacobs, 2024]
For $p=\frac12$, there exists a subsequence $(R_{n_k})$ such that
\[
\mathbb{P}(R_{n_k}\to 0)
=
\mathbb{P}(R_{n_k}\to\infty)
=
\frac12.
\]
\end{theorem*}

We now introduce the general replacement and cumulative models.
The classical series-parallel graph is a particular instance
of the replacement model.

\subsection{The replacement model} \label{replacement model}

Let $\mathcal{G} = \left(G,a,z\right)$ be a random finite doubly rooted graph. We describe the construction of a \textit{replacement model}, which is a sequence of graphs $\left\{G_n(\mathcal{G})\right\}_{n \geq 0}$. The construction is as follows: start with a graph $G_{0}(\mathcal{G})$ which consists of two vertices $v_0, u_0$ and a single edge connecting them (assume $e^-=u_0$ and $e^+=v_0$), and $G_{n+1}(\mathcal{G})$ is made by taking $G_{n}(\mathcal{G})$ and replacing each edge $e\in E\left(G_n(\mathcal{G})\right)$ with an independent copy of $(G,a,z)$ such that we identify $a$ with $e^-$ and $z$ with $e^+$.
An "equivalent" way to construct this graph is by sampling the first $k$ steps and then the remaining $n-k$ steps, which means that we sample $G_k(\mathcal{G})$ and then replace every edge with an independent copy of $G_{n-k}(\mathcal{G})$ where $k\leq n$. 
We say that a random doubly rooted graph $\mathcal{G} = \left(G,a,z\right)$ is \textit{proper} if $\mathcal{G}$ is connected and $a\neq z$. We say a replacement model $G_n(\mathcal{G})$ is \textit{proper} if $\mathcal{G}$ is proper.

We define a general distance function on graphs which is known as resistance distance.
Let $H$ be a graph and $u,v\in V(H)$, the \textit{resistance distance} between $u$ and $v$ is $\mathcal{R}(u\leftrightarrow v;H)$ where we put resistance $1$ on all edges of $H$.
The resistance distance turns the set $V(H)$ into a metric space and was studied extensively (see \cite{KleinRandic1993}); we will denote this distance between $v_0$ and $u_0$ in $G_n(\mathcal{G})$ as ${R_{n}}(\mathcal{G})$, and we also denote $C_n(\mathcal{G}):=\frac{1}{R_n(\mathcal{G})}$.
We omit $\mathcal{G}$ for the rest of this part. Let $e\in E(G_n)$, we denote by $G_e$ the copy of $G$ that we use to replace $e$ with at the next iteration and we say an edge $e'\in E(G_{n+1})$ is \textit{created} from  $e$ if $e'\in E(G_e)$, and we denote this as $e < e'$. 
Consider the edges as vertices of a tree $\mathcal{T}$ where the root vertex represents the initial edge and we connect $e$ and $e'$ if $e'$ is created from $e$ and the edge connecting them represents the decision of $G_e$. We can see that the vertices of the $n$-th generation of $\mathcal{T}$ represent the edges of $G_n$. 
One can notice that $\mathcal{T}$ is a Galton - Watson tree, where the offspring distribution is just $|E(\mathcal{G})|$. 
Notice that on one hand $\mathcal{T}$ represents a "simple" process (Galton-Watson), but this perspective ignores the rest of the structure of our graph. It's easy to see that $V(G_0)\subseteq V(G_1) \dots \subseteq V(G_n)$ for a proper replacement model, because we always add vertices.
\\
We prove \Cref{exponential_bound_resistance_conductance}, which contains two fundamental dual results regarding the expectation of $R_n$ and $C_n$, starting with the first part of the lemma, which is

$$\forall n : \mathbb{E}[C_n] \leq \mathbb{E}[C_1]^n.$$

First, we have to consider the case where $a=z$ with positive probability. In this case, if we replace the initial edge with this graph, we'll have $u_0=v_0$, hence $\mathbb{P}(C_1 = \infty) > 0$. Therefore, the inequality holds, so for the rest of the proof we'll assume $a\neq z$, i.e. we don't merge any vertices.
\newline We'll define a function $f_n$ on $V(G_n)$ recursively. For $G_0$, we define $f_0\left(u_0\right) = 0, f_0\left(v_0\right) = 1$. Let $f_n$ be our function for $G_n$ and we'll define $f_{n+1}$. Let $u\in V(G_{n+1})$, then $u$ is a vertex of $G_e$ for some $e\in E(G_n)$. We'll assign $u$ a value of

\begin{equation}\label{coherent}
f_{n+1}(u)=\left(f_n(e^+)-f_n(e^-)\right)\cdot v_{G_e}(u) + f_n(e^-) 
\end{equation}
\\
where $v_{G_e}$ is the unit voltage function on $G_e$ from $e^-$ to $e^+$, i.e., $v_{G_e}(e^-)=0,v_{G_e}(e^+)=1$; note that this is well defined since we don't merge $e^-,e^+$. Notice that if a vertex is in multiple $G_e$'s then \eqref{coherent} might not be well defined, but apparently that's not a problem.

\begin{claim}
$$\forall u\in V(G_n) :f_{n+1}(u) = f_n(u).$$
\end{claim}

\begin{proof}
Let $u\in V(G_n)$ and let $e\in E(G_n)$ be such that $u$ is a vertex of $e$. If $u=e^-$ then $v_{G_e}(u) = 0$ hence the right hand side of \eqref{coherent} equals $f_n(e^-) = f_n(u)$ and if $u=e^+$ then $v_{G_e}(u) = 1$ hence the right hand side of \eqref{coherent} equals $\left(f_n(e^+)-f_n(e^-)\right)\cdot 1 + f_n(e^-) = f_n(e^+)=f_n(u)$.
\end{proof}

From this we deduce that the functions $f_n$ are well defined, since the only vertices that are in multiple $G_e$'s are in $V(G_n)$ and we showed that their value stays the same no matter which $G_e$ we take for \eqref{coherent}. Furthermore, $f_n(u_0)=0,f_n(v_0)=1$ for all $n$.

\begin{claim}\label[claim]{calculation}
Assume $e\in E(G_n)$, then
$$\sum_{e < e'}\left(f_{n+1}\left(e'^-\right)-f_{n+1}\left(e'^+\right)\right)^2 = \left(f_{n+1}(e^-)-f_{n+1}(e^+)\right)^2 \cdot \mathcal{C}\left(e^-\leftrightarrow e^+;G_e\right)$$
where $\mathcal{C}\left(e^-\leftrightarrow e^+;G_e\right)$ is the effective conductance between $e^-$ and $e^+$ in $G_e$, notice that this is a RV.
\end{claim}

\begin{proof}
The edges $e'$ that are created from $e$ are simply the edges of $G_e$, hence

\begin{align*}
    \sum_{e < e'}\left(f_{n+1}\left(e'^-\right)-f_{n+1}\left(e'^+\right)\right)^2 & =  \sum_{e'\in E(G_e)}\left(f_{n+1}\left(e'^-\right)-f_{n+1}\left(e'^+\right)\right)^2 \\& =  \sum_{e'\in E(G_e)}\left(f_n(e^+)-f_n(e^-)\right)^2\cdot \left(v_{G_e}(e'^-)-v_{G_e}(e'^+)\right)^2 \\&=\left(f_n(e^+)-f_n(e^-)\right)^2\cdot \sum_{e'\in E(G_e)}\left(v_{G_e}(e'^-)-v_{G_e}(e'^+)\right)^2 \\& = \left(f_{n+1}(e^+)-f_{n+1}(e^-)\right)^2\cdot \mathcal{C}\left(e^-\leftrightarrow e^+;G_e\right)
\end{align*}
\\
where the last equality is by Dirichlet's principle
\end{proof}

\begin{proof}[Proof of part $1$ of \Cref{exponential_bound_resistance_conductance}]
Denote $E_n(f_n) = \sum_{e \in E(G_n)}\left(f_n\left(e^-\right)-f_n\left(e^+\right)\right)^2$ this is the power of the function $f_n$ on $G_n$, by definition:
$$E_{n+1}(f_{n+1})= \sum_{e \in E(G_{n+1})} \left(f_{n+1}\left(e^-\right)-f_{n+1}\left(e^+\right)\right)^2 = \sum_{e \in E(G_n)} \sum_{e < e'}\left(f_{n+1}\left(e'^-\right)-f_{n+1}\left(e'^+\right)\right)^2$$
We can use \Cref{calculation} to get:

\begin{align*}
    &\mathbb{E}\left[E_{n+1}(f_{n+1}) \middle| \mathcal{F}_n\right] = \\& = \sum_{e\in E(G_n)} \mathbb{E}\left[ \sum_{e < e'}\left(f_{n+1}\left(e'^-\right)-f_{n+1}\left(e'^+\right)\right)^2\middle| \mathcal{F}_n \right]\\&=\sum_{e\in E(G_n)}\mathbb{E}\left[ \left(f_{n+1}(e^-)-f_{n+1}(e^+)\right)^2 \cdot \mathcal{C}\left(e^-\leftrightarrow e^+;G_e\right)\middle| \mathcal{F}_n \right]\\&=\mathbb{E}[\mathcal{C}\left(e^-\leftrightarrow e^+;G_e\right)]\cdot \sum_{e\in E(G_n)} \left(f_n\left(e^-\right)-f_n\left(e^+\right)\right)^2\\&= E_n(f_n) \cdot\mathbb{E}[\mathcal{C}\left(a\leftrightarrow z;G_e\right)] = E_n(f_n)\cdot \mathbb{E}\left[C_1\right]
\end{align*}
\\
where $\mathcal{F}_n$ is the first $n$ stages, and the last equality is because $G_e$ is a copy of $G$ so it has the same effective conductance (identifying $a$ with $e^-$ and $z$ with $e^+$). Applying repeated expectation and induction plus the fact that $E_0(f_0)=1$ yields:

\begin{equation}\label{En}
\mathbb{E}\left[E_n\left(f_n\right)\right]=\mathbb{E}\left[C_1\right]^n
\end{equation}
\\
Recall $f_n(u_0)=0,f_n(v_0)=1$, so by Dirichlet's principle we know that the power of $f_n$ bounds the effective conductance from above, meaning:

$$\mathcal{C}\left(u_0\leftrightarrow v_0; G_n\right)\leq E_n(f_n)$$
so

$$\mathbb{E}[C_n]=\mathbb{E}\left[\mathcal{C}\left(u_0\leftrightarrow v_0; G_n\right)\right]\leq \mathbb{E}\left[E_n(f_n)\right]=\mathbb{E}[C_1]^n$$
\end{proof}

For the dual result regarding the effective resistance, we prove that

 $$\forall n :\mathbb{E}[R_n] \leq \mathbb{E}[R_1]^n.$$
 
We use a similar argument, but using flows on the graphs instead of functions on the vertices.
As in the first part, we have to tend to an "extreme" case first. If there's a positive probability that $a$ and $z$ are not in the same connected component in $\mathcal{G}$, then $\mathbb{P}(R_1=\infty) > 0$ and the inequality holds. Therefore, for the rest of the proof we'll assume that $a$ and $z$ are always in the same connected component in $\mathcal{G}$. This means WLOG that $\mathcal{G}$ is a connected graph, since other connected components which don't contain $a,z$ correspond to connected components in $G_n(\mathcal{G})$ which don't contain $u_0,v_0$ and hence don't affect the effective resistance.
\newline We construct flows $\theta_n$. For $G_0$ we define the initial value $\theta_0({u_0,v_0}) = 1$. Given our $\theta_n$ on $G_n$ we define $\theta_{n+1}$ as follows. Let $e\in \vec{E}(G_n)$, and assume that $e'\in \vec{E}(G_{n+1})$ is created from $e$, then define:
$$\theta_{n+1}(e') = \theta_n(e)\cdot i_{G_e}(e')$$
where $i_{G_e}$ is the unit current on $G_e$ from $e^-$ to $e^+$, which exists since $G_e$ is a connected graph by assumption\footnote{Since $e'$ exists, the roots of $G_e$ are distinct by the contraction
convention. As $G_e$ is connected, the unit current between them exists.}, and is a random flow as explained for $v_{G_e}$. One can see that $\theta_{n+1}(e')$ doesn't depend on the orientation of $e$ since $i_{G_e} = -i_{G_{-e}}$, so $\theta_{n+1}$ is well defined. Whenever $u_0$ and $v_0$ are distinct in $G_n$, in the following claims we show that $\theta_n$
is a unit flow. If they have already merged, then $R_n=0$, so
$R_n\leq\mathscr{E}(\theta_n)$ holds.

\begin{claim}
The function $\theta_n: \vec{E}(G_n) \rightarrow \mathbb{R}$ is a flow on $G_n$ between the two initial vertices $u_0$ and $v_0$.
\end{claim}

\begin{proof}
We need to show that 
$$\sum_{\substack{e\in \vec{E}(G_{n+1}) \\ e^- = v}} \theta_{n+1}(e) = 0$$
for all $v\in V(G_{n+1})$ except for $u_0,v_0$. Let $v\in V(G_{n+1})$ such that $v\neq u_0,v_0$, we split into two cases depending on whether $v$ is a new vertex or an old one:

\begin{description}[leftmargin=1.2cm, labelindent=0cm , style = nextline]
\item[\textbf{Case 1:} $\mathbf{v\notin V(G_n)}$]
In this case, the vertex $v$ is an ''interior'' vertex of $G_e$ for some $e\in E(G_n)$, meaning that $v$ isn't (identified as) $a$ or $z$. This implies that every edge whose head or tail is $v$, must be an edge of $G_e$. Hence using the fact that $i_{G_e}$ is a flow, and that $v\neq a,z$, we get that

$$\sum_{\substack{e'\in \vec{E}(G_{n+1}) \\ e'^- = v}} \theta_{n+1}(e') = \sum_{\substack{e' \in \vec{E}(G_e) \\ e'^- = v}} \theta_{n+1}(e') = \theta_n(e) \sum_{\substack{e' \in \vec{E}(G_e) \\ e'^- = v}} i_{G_e}(e') = 0$$

\item[\textbf{Case 2:} $\mathbf{v\in V(G_n)}$]
Instead of summing over edges of $\vec{E}(G_{n+1})$ we'll sum over edges of $\vec{E}(G_n)$.

$$\sum_{\substack{e'\in \vec{E}(G_{n+1}) \\ e'^- = v}} \theta_{n+1}(e') = \sum_{\substack{e\in \vec{E}(G_n) \\ e^- = v}}\sum_{\substack{e' \in \vec{E}(G_e) \\ e'^- = v}} \theta_{n+1}(e') = \sum_{\substack{e\in \vec{E}(G_n) \\ e^- = v}}\theta_n(e)\sum_{\substack{e' \in \vec{E}(G_e) \\ e'^- = v}} i_{G_e}(e')$$
Now notice that if $e^- = v$ then $v$ is identified as $a$ in $G_e$, hence 
$$\sum_{\substack{e' \in \vec{E}(G_e) \\ e'^- = v}} i_{G_e}(e') = \text{strength}(i_{G_e})$$
but $\text{strength}(i_{G_e}) = 1$ because $i_{G_e}$ is the unit current, so we get that

$$\sum_{\substack{e\in \vec{E}(G_n) \\ e^- = v}}\theta_n(e)\sum_{\substack{e' \in \vec{E}(G_e) \\ e'^- = v}} i_{G_e}(e') = \sum_{\substack{e\in \vec{E}(G_n) \\ e^- = v}}\theta_n(e) = 0$$
where the last equality is because $\theta_n$ is a flow. We handle the subtle case where $v$ is a merged vertex by summing their "parent" vertices instead. 
\end{description}
\end{proof}

\begin{claim}
$\theta_n$ is a unit flow on $G_n$ from $u_0$ to $v_0$.
\end{claim}

\begin{proof}
Recall $i_{G_e}$ is a unit flow from $e^-$ to $e^+$, so
$$\sum_{\substack{e'\in \vec{E}(G_e) \\ (e')^- = e^-}} i_{G_e}(e') = \text{strength}(i_{G_e})=1$$
Define $A_e = \{e'\in G_e|(e')^- = a\}$, then the strength of the flow $\theta_{n+1}$ is
$$\sum_{\substack{e'\in \vec{E}(G_{n+1}) \\ e'^- = u_0}}\theta_{n+1}(e') = \sum_{\substack{e\in \vec{E}(G_n) \\ e^- = u_0}}\left(\sum_{e'\in A_e} \theta_{n+1}(e')\right) = \sum_{\substack{e\in \vec{E}(G_n) \\ e^- = u_0}}\theta_n(e) = 1$$
because $\theta_n$ is a unit flow by assumption
\end{proof}

\begin{proof}[proof of part 2 of \Cref{exponential_bound_resistance_conductance}]
A similar calculation as in \Cref{calculation} shows that for every $e\in E(G_n)$
$$\sum_{e < e'}\theta_{n+1}(e')^2 = \theta_n(e)^2\cdot \mathcal{R}(e^-\leftrightarrow e^+;G_e)$$

Now consider the energy of the flow $\theta_n$ on $G_n$ meaning $\mathscr{E}(\theta_n):=\sum_{e\in E(G_n)} \theta_n(e)^2$, with a similar calculation as in \Cref{calculation} and repeated expectation we get:
$$\mathbb{E}\left[\mathscr{E}(\theta_{n+1})\right] = \mathbb{E}\left[\mathcal{R}(a\leftrightarrow z;G)\right] \cdot \mathbb{E}\left[\mathscr{E}(\theta_n)\right] = \mathbb{E}\left[R_{1}\right] \cdot \mathbb{E}\left[\mathscr{E}(\theta_n)\right]$$
Using induction and $\mathbb{E}\left[\mathscr{E}(\theta_0)\right] = 1$ yields $\mathbb{E}\left[\mathscr{E}(\theta_n)\right] = \mathbb{E}\left[R_{1}\right]^n$ and by Thomson's principle we deduce $\mathbb{E}\left[{R}_n\right] \leq \mathbb{E}[R_1]^n$.
\end{proof}
One can see that a similar argument yields the following result, which is a bit stronger:

\begin{lemma}\label[lemma]{improved}
For every $k,l$ we have:
$$\mathbb{E}[R_{k+l}]\leq \mathbb{E}[R_k]\mathbb{E}[R_l]\quad\quad \mathbb{E}[C_{k+l}]\leq \mathbb{E}[C_k]\mathbb{E}[C_l]$$
\end{lemma}

We will prove this for the conductances, since the dual proof is similar. Recall that we can construct $G_{k+l}$ by sampling $G_k$ and then on every edge build an independent copy of $G_l$ which we can consider as the new $G_e$. Take $f_1$ to be the unit voltage function on $G_k$ and take $f_{G_e}$ to be the unit voltage function of $G_e$ and for each $u\in G_{k+l}$, if $u\in G_e$ then define $f(u)=\left(f_1(e^+)-f_1(e^-)\right)\cdot f_{G_e}(u) + f_1(e^-)$. Similarly, we can check that $f$ is well defined regardless of which $G_e$ you choose for each vertex, and a simple calculation like in \Cref{calculation} yields:

$$\sum_{e\in E(G_{k+l})} \left(f(e^-)-f(e^+)\right)^2 = \sum_{e\in E(G_k)}\left(f(e^-)-f(e^+)\right)^2\cdot \mathcal{C}(e^-\leftrightarrow e^+;G_e)$$
using repeated expectation like before, we see that the expectation of the power of $f$ is

$$\mathbb{E}\left[\sum_{e\in E(G_k)}\left(f(e^-)-f(e^+)\right)^2\right]\cdot \mathbb{E}\left[\mathcal{C}(a \leftrightarrow z;G_l)\right]=\mathbb{E}\left[\mathcal{C}(a\leftrightarrow z;G_k)\right]\cdot \mathbb{E}\left[\mathcal{C}(a \leftrightarrow z;G_l)\right]=\mathbb{E}[C_k]\mathbb{E}[C_l]$$
since all the $G_e$'s are copies of $G_l$, hence by Dirichlet's principle the result follows.

\begin{corollary}
The sequence $\log\left(\mathbb{E}\left[R_n\right]\right)$ is a sub-additive sequence, and so is $\log\left(\mathbb{E}\left[C_n\right]\right)$.
\end{corollary}

Using Fekete's lemma, we get the following result.

\begin{corollary}
For a proper replacement model, if $\mathbb{E}[R_1], \mathbb{E}[C_1] < \infty$, then the sequence $\frac{\log\left(\mathbb{E}\left[R_n\right]\right)}{n}$ converges, and so does $\frac{\log\left(\mathbb{E}\left[C_n\right]\right)}{n}$.
\end{corollary}

\subsection{The Cumulative model}

We start this section by constructing a different process, which is called the \textit{cumulative model}. To this end, we assume that $\mathcal{G}$ is proper, i.e., we don't allow shrinking or disconnecting any edges.
\newline The construction is as follows: start with a graph $\widehat{G}_{0}(\mathcal{G})$ which consists of two vertices $v_0,u_0$ and a single edge connecting them. Given $\widehat{G}_{n}(\mathcal{G})$ we recursively construct $\widehat{G}_{n+1}(\mathcal{G})$ as follows - for every edge that was created at the n-th iteration\footnote{for the base case we assume the first edge was created at the first iteration} we connect an independent copy of $\left(G,a,z\right)$ parallel to it, where we identify $a$ as $e^-$ and $z$ as $e^+$. The difference between this model and the previous one is that edges that are added always remain, hence its name.

\begin{observation}\label[observation]{coupling}
There's a natural coupling between the sequences $\{G_{n}\}_{n\geq 0}$ and $\{\widehat{G}_{n}\}_{n\geq 0}$ by considering $\widehat{G}_n$ to be (as we said) the union of $G_0,\dots ,G_n$, meaning ${G_{i}}$ is the subgraph of all the edges that were created at the $i$-th iteration of the construction of $\widehat{G}_{n}$. We say that $G_i$ is the $i$-th layer of $\widehat{G}_{n}$.
\end{observation}

We denote the resistance distance between $u_0$ and $v_0$ in $\widehat{G}_n$ as $\widehat{R}_n$ and $\widehat{C}_n:=\frac{1}{\widehat{R}_n}$, we omit $\mathcal{G}$ here as well. Notice that with this coupling we also get that $\widehat{G}_n$ is a subgraph of $\widehat{G}_{n+1}$, hence $\widehat{R}_n$ is a monotonically decreasing sequence since adding edges can only reduce the effective resistance (monotonicity principle) and of course it's bounded below by $0$. Therefore the sequence $\widehat{R}_n$ converges almost surely to a RV which we will denote by $\widehat{R}_\infty$. For the rest of this paper we'll assume the coupling stated in \Cref{coupling}, also, notice this coupling induces a coupling between $\{R_{n}\}_{n\geq 0}$ and $\{\widehat{R}_{n}\}_{n\geq 0}$ as the following lemma demonstrates.

\begin{lemma}\label[lemma]{parbound}
In the coupling mentioned above, we have
$$\forall n: \widehat{R}_{n} \leq \frac{1}{\sum_{i=0}^n \frac{1}{R_{i}}}$$
\end{lemma}

\begin{proof}
Let $f$ be the unit voltage function on $\widehat{G}_n$ consider the restriction of $f$ to the layers meaning $g_i = \restr{f}{V(G_i)}$ for $0\leq i\leq n$. we can see that $g_i$ is a function on $V(G_i)$ and we can see that $g_i(u_0) = 0, g_i(v_0) = 1$ for all $i$ since $f$ satisfies it, therefore by Dirichlet's principle:

$$\forall 0\leq i\leq n: C_i\leq \sum_{e\in E(G_i)} \left(g_i(e^-)-g_i(e^+)\right)^2 = \sum_{e\in E(G_i)} \left(f(e^-)-f(e^+)\right)^2$$
Summing over all $i$ we get:

$$\sum_{i=0}^n C_i\leq  \sum_{i=0}^n \sum_{e\in E(G_i)} \left(f(e^-)-f(e^+)\right)^2 = \sum_{e\in E\left(\widehat{G}_n\right)}\left(f(e^-)-f(e^+)\right)^2 = \frac{1}{\widehat{R}_n}$$
where the last equality is due to Dirichlet's principle, using $C_i=\frac{1}{R_i}$ we get
$$\widehat{R}_n \leq \frac{1}{\sum_{i=0}^n C_i} = \frac{1}{\sum_{i=0}^n \frac{1}{R_{i}}}$$
\end{proof}

\begin{corollary}\label[corollary]{bound}
If $\widehat{R}_\infty > 0$ then $R_n\rightarrow \infty$ and if $R_n \rightarrow 0$ then 
$\widehat{R}_\infty = 0$
\end{corollary}

\begin{proof}
    Taking $n\rightarrow \infty$ yields 
    $$\widehat{R}_\infty \leq \frac{1}{\sum_{n=0}^\infty \frac{1}{R_n}}$$
    If $\widehat{R}_\infty > 0$ then $\sum_{n=0}^\infty \frac{1}{R_n} < \infty$, which means 
    $R_n \rightarrow \infty$, and if $R_n \nrightarrow \infty$ then 
    $\sum_{i=0}^\infty \frac{1}{R_i} = \infty$, so $\widehat{R}_\infty = 0$.
\end{proof}

\begin{proof}[proof of \Cref{conductance}]
Consider the functions $f_n$ we defined on $G_n$ in the proof of \Cref{exponential_bound_resistance_conductance}. We can see that $f_n$ is also a function on $\widehat{G}_n$ since $V(\widehat{G}_n)=V(G_n)$, and in \eqref{En} we proved that

$$\mathbb{E}\left[E_n\left(f_n\right)\right]=\mathbb{E}[C_1]^n$$
We can see that the power of $f_n$ on $\widehat{G}_n$ is $\sum_{i=0}^n E_i(f_n)$ because the union of $G_i$ is edge disjoint, so using Dirichlet's principle yields (recall $f_n(u_0)=0,f_n(v_0)=1$):

$$\mathbb{E}\left[\widehat{C}_n\right]\leq \sum_{k=0}^n\mathbb{E}[C_1]^k$$
By our assumption, this series converges, so $\lim_{n\rightarrow \infty}\widehat{C}_n$
is of finite expectation (monotone convergence theorem), which implies that $\widehat{C}_\infty<\infty$ almost surely, equivalently, $\widehat{R}_\infty > 0$ almost surely as we wanted.
\end{proof}

\subsection{Path-replacement models}\label{path replacement}

An edge of a graph is called a \textit{bridge} between the vertices $a$ and $z$ if its removal disconnects them. Denote the number of \textit{bridges} between $a$ and $z$ in a random doubly rooted graph 
$\mathcal{G} = (G,a,z)$ as $B(\mathcal{G})$. In this part, we will prove the following

\begin{theorem*}[\Cref{bridges}]
    Assume $\mathcal{G}=(G,a,z)$ is a proper random doubly rooted graph such that $\mathbb{E}\left[B(\mathcal{G})\right] > 1$, then 
    $$\mathbb{P}\left(\widehat{R}_\infty(\mathcal{G}) > 0\right) > 0$$
\end{theorem*}

The first step is to reduce the problem to an easier model. A \textit{path-replacement} model is a replacement model $G_n(\mathcal{G})$ where $\mathcal{G}$ is a path of length $k$ connecting $a$ and $z$ with probability $p_k$, and $\sum_{k = 0} ^\infty p_k =1$; meaning we only replace an edge with a path of some length, possibly of length $0$.

\begin{claim}\label[claim]{path-replacement claim}
Let $G_n(\mathcal{G})$ be a path-replacement model where $p_0=0$ and $p_1 < 1$, then 
$$\mathbb{P}\left(\widehat{R}_\infty(\mathcal{G}) > 0 \right) = 1$$
\end{claim}

\begin{proof}
We can calculate the expectation of the conductance at the first step to get
$$\mathbb{E}\left[C_1(\mathcal{G}) \right] = \sum_{l = 1} ^ \infty p_l\cdot \frac{1}{l} < 1$$
Therefore, applying \Cref{conductance} we get that
$\mathbb{P}\left( \widehat{R}_\infty(\mathcal{G}) > 0 \right) = 1$
\end{proof}

It's easy to see that in the case of path-replacement models, there is an equivalence between the Galton-Watson tree $\mathcal{T}$ defined in \Cref{replacement model} and the process $G_n$ -- if we know $\mathcal{T}$ we can construct $G_n$ for all $n$ since every edge is always replaced with a path of the edges that were created from it.
\\
Let $G_n(\mathcal{G})$ be a general replacement model with a Galton-Watson tree $\mathcal{T}$, contract all the edges of $G_n(\mathcal{G})$ who aren't bridges between $u_0$ and $v_0$ and denote the induced graph as $H_n$. We say a vertex of $\mathcal{T}$ (at the $n$-generation) is a $n$-bridge if it corresponds to an edge of $H_n$. One can notice the following property of bridges.

\begin{claim}\label[claim]{bridge}
    Let $e\in E\left(G_n(\mathcal{G})\right)$ then $e$ is a $n$-bridge if and only if there exists 
    $e'\in E\left(G_{n-1}(\mathcal{G})\right)$ such that $e'$ is a $n-1$-bridge and $e$ is a bridge in $G_{e'}$ between $e'^-$ and $e'^+$
\end{claim}

The claim simply means that the $n$-bridges created from a certain $n-1$-bridge are the bridges of the copy of $\mathcal{G}$ which replaces it, and that $n$-bridge can only be created from $n-1$-bridges.
Therefore, if we define the path $\mathcal{H}$ as the random graph obtained by contracting all edges which are not bridges between $a$ and $z$ in $\mathcal{G}$, then $H_n= G_n(\mathcal{H})$ is a path-replacement model. Due to \Cref{bridge} we can also say that the collection of bridges in $\mathcal{T}$ is a Galton-Watson sub-tree of $\mathcal{T}$ which we'll denote as $\widetilde{\mathcal{T}}$, and its offspring distribution is simply $B(\mathcal{G})$.

Consider the reduced sub-tree of the vertices of $\widetilde{\mathcal{T}}$ with an infinite line of descent and denote this sub-tree as $\widetilde{\mathcal{T}}'$. We know that $\widetilde{\mathcal{T}}'$ conditioned on non-extinction is a Galton-Watson tree \cite{Lyons_Peres_2017}, hence we can consider the path-replacement model induced from it which we'll denote as $G_n(\mathcal{H}')$. One can see that erasing a vertex in $\widetilde{\mathcal{T}}$ is equivalent to contracting the corresponding edge in the replacement model. Therefore, given non-extinction of $\widetilde{\mathcal{T}}$, the replacement model $G_n(\mathcal{H}')$ is obtained by taking $G_n(\mathcal{H})$ and contracting all the edges who aren't in 
$\widetilde{\mathcal{T}}'$ -- we'll assume this coupling until the end of the part. It's important to note that $\widehat{R}_n(\mathcal{H}')$ are defined only on the event 
$A = \left\{\widetilde{\mathcal{T}} \text{ survives}\right\}$ since only then $\mathcal{H'}$ is proper, so for convenience one can define $\widehat{R}_n(\mathcal{H}')$ to be $0$ on $A^c$. We wish to study the relation of this model with $G_n(\mathcal{G})$.

\begin{claim}\label[claim]{thebound}
 On the event $A$ we have $\widehat{R}_n(\mathcal{H}')\leq\widehat{R}_{n}(\mathcal{G})$ for all $n$, and therefore $\widehat{R}_{\infty}(\mathcal{H}')\leq\widehat{R}_{\infty}(\mathcal{G})$
\end{claim}

\begin{proof}
As we said, given non-extinction of $\widetilde{\mathcal{T}}$, the graph $G_n(\mathcal{H}')$ is obtained by contracting some edges of $G_n(\mathcal{H})$, which is obtained by contracting some edges of $G_n(\mathcal{G})$. This means $G_n(\mathcal{H}')$ is obtained by contracting some edges of $G_n(\mathcal{G})$, hence $\widehat{G}_n(\mathcal{H}')$ is also obtained by contracting some edges of $\widehat{G}_n(\mathcal{G})$. Thus, the result immediately follows from the monotonicity theorem.
\end{proof}

Using Galton-Watson theory, we can understand the offspring distribution of the Galton-Watson tree $\widetilde{\mathcal{T}}'$, which corresponds to the path-replacement model $G_n(\mathcal{H}')$.

\begin{theorem}[\cite{Lyons_Peres_2017} section $5.7$]\label[theorem]{Galton-Watson book}
The offspring distribution of $\widetilde{\mathcal{T}}'$ given $A$ is:

$$q_k = \sum_{j\geq k} p_j\cdot \binom{j}{k}(1-Q)^{j-k}Q^{k-1}$$
for $k\geq 1$ where $Q=\mathbb{P}(A)$
\end{theorem}

\begin{lemma} \label[lemma]{almost surely}
$\mathbb{P}\left(\widehat{R}_\infty(\mathcal{H}' ) > 0 \middle| A \right) = 1$
\end{lemma}

\begin{proof}
Assume $\widetilde{\mathcal{T}}$ survives. Due to \Cref{Galton-Watson book} we know the distribution of the length of the path of the replacement model $G_n(\mathcal{H}')$ -- we replace every edge with a path of length $k$ with probability $q_k$ for $k\geq 1$. Furthermore, $q_1 < 1$ because $p_1 < 1$ (and $q_0=0$), hence by \Cref{path-replacement claim} we get that $\mathbb{P}\left(\widehat{R}_\infty(\mathcal{H}') > 0 \middle| A \right) = 1$.
\end{proof}
Now we can prove the main theorem.

\begin{proof}[proof of \Cref{bridges}]
Applying \Cref{thebound} we get that 
$$\mathbb{P}\left(\widehat{R}_\infty(\mathcal{H}') > 0 \middle| A \right)\leq \mathbb{P}\left(\widehat{R}_\infty(\mathcal{G}) > 0 \middle| A\right)$$
By \Cref{almost surely}, $\mathbb{P}\left(\widehat{R}_\infty(\mathcal{H}') > 0 \middle| A\right) = 1$ which means $\mathbb{P}\left(\widehat{R}_\infty(\mathcal{G}) > 0\right) \geq \mathbb{P}(A) = Q$. Recall $\widetilde{\mathcal{T}}$ has offspring distribution of $B(\mathcal{G})$, but we assume 
$\mathbb{E}[B(\mathcal{G})] > 1$ hence $\widetilde{\mathcal{T}}$ survives with positive probability, which means $Q > 0$ so the result follows.
\end{proof}

In the following parts, we explore specific replacement and cumulative models.

\section{The Generalized Series-Parallel model}\label{series parallel}

Let $p\in [0,1]$ and $k,m\geq 2$, we introduce special cases of the replacement and cumulative model. Our random doubly rooted graph $\mathcal{G} = (G,a,z)$ is a path of length $k$ connecting the vertices $a$ and $z$ with probability $p$, or a graph which contains two vertices $a,z$ who have $m$ different edges connecting them with probability $1-p$. We denote ${R_{n}}(p,k,m):=R_n(\mathcal{G}),\widehat{R}_{n}(p,k,m):=\widehat{R}_n(\mathcal{G})$
and similarly for the graphs $G_n(\mathcal{G})$ and $\widehat{G}_n(\mathcal{G})$, and also for $\widehat{R}_\infty(\mathcal{G})$. Our main goal in this part is to prove \Cref{main}; We'll be using the relationships between the replacement and cumulative model.

\begin{lemma}\label[lemma]{duality}
Duality principle, for all $n$:
$$\frac{1}{R_{n}(p,k,m)}\stackrel{d}{=}R_{n}(1-p,m,k)$$
Furthermore, this distributional equality is true for joint distributions of the graphs $G_n(p,k,m)$ and $G_n(1-p,m,k)$.
\end{lemma}

\begin{proof}
Like the proof for $k=m=2$ at \cite{series-parallel}, we'll use induction on $n$, for $n=0$ by definition both sides are $1$, now let's assume it's true for $n$ and prove for $n+1$. Recall the construction of 
$G_{n+1}(p,k,m)$ using samples of $G_n(p,k,m)$ and connecting them in a certain way, this means that we can construct $R_{n+1}(p,k,m)$ as such:

$$R_{n+1}(p,k,m)=\begin{cases}
&\sum_{i=1}^k R_n^{(i)}(p,k,m), \ \text{with probability $p$} \\&
\frac{1}{\sum_{i=1}^m \frac{1}{R_n^{(i)}(p,k,m)}}, \ \text{with probability $1-p$}
\end{cases}$$
\\
where $R_n^{(i)}(p,k,m)$ are independent samples of $R_n(p,k,m)$, so:

$$\frac{1}{R_{n+1}(p,k,m)}=\begin{cases}
&\frac{1}{\sum_{i=1}^k R_n^{(i)}(p,k,m)}, \ \text{with probability $p$} \\&
\sum_{i=1}^m \frac{1}{R_n^{(i)}(p,k,m)}, \ \text{with probability $1-p$}
\end{cases}$$
\\
Similarly,

$$R_{n+1}(1-p,m,k)=\begin{cases}
    &\frac{1}{\sum_{i=1}^k \frac{1}{R_n^{(i)}(1-p,m,k)}}, \ \text{with probability $p$}\\&
    \sum_{i=1}^m R_n^{(i)}(1-p,m,k), \ \text{with probability $1-p$}
\end{cases}$$
\\
Our induction hypothesis yields $\frac{1}{R_n^{(i)}(p,k,m)}\stackrel{d}{=}R_n^{(i)}(1-p,m,k)$ for all $i$, hence:

$$\frac{1}{\sum_{i=1}^k \frac{1}{R_n^{(i)}(1-p,m,k)}}\stackrel{d}{=}\frac{1}{\sum_{i=1}^k R_n^{(i)}(p,k,m)}\quad \qquad \quad\sum_{i=1}^m R_n^{(i)}(1-p,m,k)\stackrel{d}{=}\sum_{i=1}^m \frac{1}{R_n^{(i)}(p,k,m)}$$
So we indeed get $R_{n+1}(1-p,m,k)\stackrel{d}{=} \frac{1}{R_{n+1}(p,k,m)}$ and the result follows. Notice that the proof above induces a joint coupling between $\{G_n(p,k,m)\}_n$ and $\{G_n(1-p,m,k)\}_n$ by switching parallel and series connections. Hence we can use this duality even when $n\rightarrow \infty$.
\end{proof}

\begin{lemma}
Let $p\leq p'$ then:
$$R_{n}(p,k,m)\leq_{st}R_{n}(p',k,m)$$
\end{lemma}

\begin{proof}
We prove this by induction, the base case is trivial, hence suppose we have such coupling for $n$ and we'll recursively define a coupling between $G_{n+1}(p',k,m)$ and $G_{n+1}(p,k,m)$ such that 
$R_{n+1}(p,k,m)\leq R_{n+1}(p',k,m)$. Denote their initial edges\footnote{the edges of $G_0(p',k,m),G_0(p,k,m)$} as $e_0$ and $e_1$ respectively, and at the first step

\begin{enumerate}
    \item with probability $p$ replace $e_0$ and $e_1$ with a series connection
    
    \item with probability $1-p'$ replace $e_0$ and $e_1$ with a parallel connection
    
    \item with probability $p'-p$, replace $e_0$ with a series connection and $e_1$ with a parallel connection
\end{enumerate}
This creates copies of $G_1(p,k,m)$ and $G_1(p',k,m)$. Then, using the induction hypothesis, take independent copies $R_n^{(i)}(p',k,m)$ of $R_n(p',k,m)$ and independent copies $R_n^{(i)}(p,k,m)$ of $R_n(p,k,m)$ such that $R_n^{(i)}(p,k,m)\leq R_n^{(i)}(p',k,m)$ for all $i$. 
Now, put the resistances $R_n^{(i)}(p',k,m)$ on the edges of the copy $G_1(p',k,m)$ and $R_n^{(i)}(p,k,m)$ on the edges of the copy of $G_1(p,k,m)$. 
Let's prove this coupling yields our desired inequality. With probability $p$ we have

$$R_{n+1}(p,k,m)=\sum_{i=1}^k R_n^{(i)}(p,k,m)\leq \sum_{i=1}^k R_n^{(i)}(p',k,m) = R_{n+1}(p',k,m)$$
with probability $1-p'$ we have

$$R_{n+1}(p,k,m)=\frac{1}{\sum_{i=1}^m \frac{1}{R_n^{(i)}(p,k,m)}}\leq \frac{1}{\sum_{i=1}^m \frac{1}{R_n^{(i)}(p',k,m)}}=R_{n+1}(p',k,m)$$
and with probability $p'-p$ we have:

$$R_{n+1}(p,k,m)=\frac{1}{\sum_{i=1}^m \frac{1}{R_n^{(i)}(p,k,m)}}\leq  R_n^{(1)}(p,k,m)\leq  \sum_{i=1}^k R_n^{(i)}(p',k,m) = R_{n+1}(p',k,m)$$
where $R_n^{(i)}(p,k,m)$ are independent samples of $R_n(p,k,m)$ and where $R_n^{(i)}(p',k,m)$ are independent samples of $R_n(p',k,m)$, and the result follows.
\end{proof}

\begin{claim}\label[claim]{analog}
Denote $f(x) = p(1-(1-x)^k) + (1-p)x^m - x$ and $x = \mathbb{P}(\widehat{R}_\infty(p,k,m)>0)$, then $f(x) = 0$
\end{claim}

\begin{proof}
    Using the law of total probability and the fact that $\widehat{R}_n$ always converges, we get
    $$x = p(1-(1-x)^k) + (1-p)x^m$$
\end{proof}

In the following claims, we analyze this recursive equation

\begin{claim}\label[claim]{existance}
The equation $f(x) = 0$ has at most one solution in $(0,1)$ for all $k,m\geq 2$ and $p\in [0,1]$, except for the case $k = m =2,p = \frac{1}{2}$.
\end{claim}

\begin{proof}
Notice that $f(0)=f(1)=0$ and consider the second derivative in $[0,1]$
$$f''(x) = -pk(k-1)(1-x)^{k-2}+m(m-1)(1-p)x^{m-2}$$
Notice that $-pk(k-1)(1-x)^{k-2}$ is increasing for $k\geq 2$ and strictly increasing for $k > 2$. Similarly, the function $m(m-1)(1-p)x^{m-2}$ is increasing for $m\geq 2$ and strictly increasing for $m > 2$. 
\\
Let's split into two cases:

\begin{itemize}
\item If $\max \{k,m\} > 2$ then $f''$ is a sum of two increasing functions where one of them is strictly increasing and therefore it's also strictly increasing, hence it has at most one root in $[0,1]$.

\item Otherwise, if $k = m = 2$ then one can see $f'' = -2p + 2(1-p) = 2 - 4p$ is constant, so for 
$p\neq \frac{1}{2}$ of course $f''$ has no root in $[0,1]$.
\end{itemize}

Overall, in any case we get that $f''$ has at most one root in $[0,1]$. Recall that $f(0) = f(1) = 0$, so if $f$ had at least two roots in $(0,1)$, then it would have had at least $4$ roots in $[0,1]$ which means $f''$ would have had at least two roots in $[0,1]$ which is a contradiction, hence the result follows. 
\end{proof}

\begin{claim} \label[claim]{recursive}
Assume $\max\{k,m\} > 2$ and let $p\in (\frac{1}{k},\frac{m-1}{m})$ then there is a unique solution in $(0,1)$ to the equation:
$$x = p(1-(1-x)^k) + (1-p)x^m$$
We denote this unique solution as $x_0(p,k,m)$.
\end{claim}

\begin{proof}
We will prove existence and the uniqueness will follow from \Cref{existance}. Consider $f(x)$ defined earlier, its derivative is 
$$f'(x) = pk(1-x)^{k-1}+(1-p)mx^{m-1} - 1$$
Since $m\geq 2$ we get that $f'(0) = pk - 1$ which is positive because $p>\frac{1}{k}$. Therefore, 
$f(0) = 0$ and $f'(0) > 0$ so for $\varepsilon_0>0$ small enough, $f(\varepsilon_0) > 0$.
\\
Similarly, $k\geq 2$ so $f'(1) = (1-p)m - 1$, but $p < \frac{m-1}{m}$ so this is positive. Therefore we have $f(1) = 0$ and $f'(1) > 0$ so for $\varepsilon_1 >0$ small enough, $f(1-\varepsilon_1) < 0$. Using the intermediate value theorem we deduce that there exists some $x_0\in (0,1)$ such that $f(x_0) = 0$. 
\end{proof}

\begin{claim}\label[claim]{equation duality}
Assume $\max\{k,m\} > 2$, then we have the following duality principle

$$\forall \textstyle{p\in \left(\frac{1}{k} , 1-\frac{1}{m}\right)}:x_0(1-p,m,k) = 1 - x_0(p,k,m)$$
\end{claim}

\begin{proof}
Plugging $x = 1 - x_0(p,k,m)$ in the equation $x = (1-p)(1-(1-x)^m) + px^k$ we get equality, hence by uniqueness we get the desired result.
\end{proof}

Consider the number of edges of $G_n(p,k,m)$ that connect $a$ and $z$. This is a Galton-Watson process with offspring distribution $m$ with probability $1-p$ and $0$ otherwise, denote it as $Y_n(p,m)$ as it doesn't depend on $k$.

\begin{claim}\label[claim]{parallel}
If the process $Y_n(p,m)$ survives then $\widehat{R}_\infty(p,k,m)=0$
\end{claim}

\begin{proof}
If this process survives then particularly $Y_n(p,m)\geq 1$ for all $n$. Notice that from the monotonicity principle we have $R_n(p,k,m)\leq \frac{1}{Y_n(p,m)}$. 
Thus, we deduce $R_n(p,k,m) \leq 1$ for all $n$, so applying \Cref{parbound} yields 
$\widehat{R}_\infty(p,k,m)\leq \frac{1}{n}\rightarrow 0$.
\end{proof}

\begin{claim}\label[claim]{GW}
Assume $\max\{k,m\} > 2$ and let $p\in(\frac{1}{k},\frac{m-1}{m})$, then:

$$\mathbb{P}\left(\widehat{R}_\infty(p,k,m)>0\right)\in (0,1)$$
\end{claim}

\begin{proof}
Firstly, since $p > \frac{1}{k}$ then by \Cref{bridges} we know that $\mathbb{P}\left(\widehat{R}_\infty(p,k,m)>0\right) > 0$.
\\
Furthermore, one can see that for $p < \frac{m-1}{m}$ the process $Y_n(p,m)$ survives with positive probability, hence by \Cref{parallel} we get $\mathbb{P}\left(\widehat{R}_\infty(p,k,m)=0\right) >0$ so $\mathbb{P}\left(\widehat{R}_\infty(p,k,m)>0\right) <1$.
\end{proof}

\begin{lemma}\label[lemma]{first}
Assume $\max\{k,m\} > 2$ and let $p\in(\frac{1}{k},\frac{m-1}{m})$, then $R_n(p,k,m)$ almost surely converges to either $0$ or $\infty$ and

$$\mathbb{P}\left(R_n(p,k,m)\xrightarrow[n\rightarrow\infty]{}\infty \right) = x_0(p,k,m)$$         
\end{lemma}

\begin{proof}
Let $p\in \left(\frac{1}{k},\frac{m-1}{m}\right)$, we know that $\mathbb{P}(\widehat{R}_\infty(p,k,m)>0)$ is a solution to $f(x) = 0$. Therefore, by \Cref{recursive} we get:

$$\mathbb{P}\left(\widehat{R}_\infty(p,k,m)>0\right)\in \{0,x_0(p,k,m),1\}$$
Furthermore, using \Cref{GW} we know that for $p\in\left(\frac{1}{k},\frac{m-1}{m}\right)$ this probability is in $(0,1)$, so

\begin{equation} \label{prob}
\mathbb{P}\left(\widehat{R}_\infty(p,k,m)>0\right)=x_0(p,k,m)
\end{equation}
which, by \Cref{bound}, means that

\begin{equation}\label{bigger}
\mathbb{P}\left(R_n(p,k,m)\rightarrow \infty\right)\geq x_0(p,k,m) . 
\end{equation}
On the other hand, 
$\mathbb{P}\left(R_n(p,k,m)\rightarrow \infty\right) = \mathbb{P}\left(\frac{1}{R_n(p,k,m)}\rightarrow 0\right)$, and by \Cref{duality} we have 

$$\mathbb{P}\left(\frac{1}{R_n(p,k,m)}\rightarrow 0\right) = \mathbb{P}\left(R_n(1-p,m,k)\rightarrow 0\right)$$
so combining we get

\begin{equation}\label{dual}
\mathbb{P}\left(R_n(p,k,m)\rightarrow \infty\right) = \mathbb{P}\left(R_n(1-p,m,k)\rightarrow 0\right)
\end{equation}
Now notice that $1-p\in \left(\frac{1}{m},\frac{k-1}{k}\right)$. Using \eqref{prob} with $1-p$ yields

$$\mathbb{P}\left(\widehat{R}_\infty(1-p,m,k)>0\right)=x_0(1-p,m,k)\stackrel{\ref{equation duality}}{=} 1-x_0(p,k,m)$$ 
Applying \Cref{bound} again, we deduce 

$$\mathbb{P}\left(R_n(1-p,m,k)\rightarrow 0\right)\leq \mathbb{P}\left(\widehat{R}_\infty(1-p,m,k) = 0\right) = x_0(p,k,m)$$
hence by \eqref{dual} we have:

\begin{equation}\label{smaller}
\mathbb{P}\left(R_n(p,k,m)\rightarrow \infty\right)\leq x_0(p,k,m)
\end{equation}
Combining \eqref{bigger} and \eqref{smaller} we get $\mathbb{P}\left(R_n(p,k,m)\rightarrow \infty\right) = x_0(p,k,m)$. Using this with $1-p$ yields

$$\mathbb{P}\left(R_n(p,k,m)\rightarrow 0\right) = \mathbb{P}\left(R_n(1-p,m,k)\rightarrow \infty\right)=x_0(1-p,m,k) \stackrel{\ref{equation duality}}{=} 1-x_0(p,k,m)$$ 
which proves the desired result.
\end{proof}

Now we want to solve for the case where $p\notin (\frac{1}{k},\frac{m-1}{m})$. To do this, we will analyze the recursive equation like in \Cref{existance}. 
We'll assume $\max\{k,m\} \geq 3$ which implies $\frac{m-1}{m} > \frac{1}{k}$.

\begin{claim}\label[claim]{edge}
Assume $\max\{k,m\} > 2$ and let $p\geq \frac{m-1}{m}$, then
$$\forall x\in (0,1): f(x) > 0$$
\end{claim}

\begin{proof}
Notice $f'(0) > 0$ because $p > \frac {1}{k}$, so, since $f(0) = 0$ we know that there is $\epsilon\in (0,1)$ such that $f(\epsilon) > 0$. Assume towards contradiction that there exists $c\in (0,1)$ such that $f(c) \leq 0$. Using the intermediate value theorem, we can assume, without loss of generality, that $f(c) = 0$ which means $f$ has at least three roots in $[0,1]$. Therefore, by Lagrange's theorem, $f'$ has at least two roots in $(0,1)$. We can see that $f'(1) \leq 0$ because $p \geq \frac{m-1}{m}$, so we split into two cases.

\begin{description}[leftmargin=1.2cm, labelindent=0cm , style = nextline]
\item[\textbf{Case 1:} $\mathbf{f'(1) = 0}$]
 
In this case, $f'$ would have at least three roots in $[0,1]$ which would imply that $f''$ has at least two roots in $(0,1)$. This contradicts \Cref{existance}.

\item[\textbf{Case 2:} $\mathbf{f'(1) < 0}$]
In this case:

\begin{itemize}
    \item $f(0) = f(c) = 0$ and $f'(0) > 0$ which implies that there exists a maximum point $d_1\in (0,c)$
    
    \item $f(1) = f(c) = 0$ and $f'(1) < 0$ which implies that there exists a maximum point $d_2\in (c,1)$
\end{itemize}

but, since $d_1$ and $d_2$ are maximum points, this means that there exists a minimum point $d_3\in (d_1,d_2)$ between them. This implies $f'$ has at least three roots in $(0,1)$, which again contradicts \Cref{existance} like we've mentioned before, hence the result follows.
\end{description}
\end{proof}

\begin{lemma}\label[lemma]{second}
    Assume $\max\{k,m\} > 2$ and $p\leq \frac{1}{k}$, then $R_n(p,k,m)\xrightarrow{a.s.} 0$ and if $p\geq \frac{m-1}{m}$ then $R_n(p,k,m)\xrightarrow{a.s.}\infty$.
\end{lemma}

\begin{proof}
We'll split the proof into two parts

\begin{itemize}
    \item If $p\geq \frac{m-1}{m}$ then as we said, $\mathbb{P}\left(\widehat{R}_\infty(p,k,m)>0\right)$ is a solution to $f(x) = 0$ but due to \Cref{edge} we get that $\mathbb{P}\left(\widehat{R}_\infty(p,k,m)>0\right)\in \{0,1\}$. Since $\max\{k,m\} \geq 3$ we know that $\frac{m-1}{m} > \frac{1}{k}$ which means $p > \frac{1}{k}$ so by \Cref{bridges} we get that $\mathbb{P}\left(\widehat{R}_\infty(p,k,m)>0\right) > 0$, hence $\mathbb{P}\left(\widehat{R}_\infty(p,k,m)>0\right) = 1$. Applying \Cref{bound} yields $\mathbb{P}\left(R_n(p,k,m)\rightarrow \infty \right) \geq 1$, so $\mathbb{P}\left(R_n(p,k,m)\rightarrow \infty \right) = 1$.

    \item If $p\leq \frac{1}{k}$ we can use duality like in the proof of \Cref{first} to get:
    $$\mathbb{P}\left(R_n(p,k,m)\rightarrow 0\right) = \mathbb{P}\left(R_n(1-p,m,k)\rightarrow \infty\right)$$
    Notice $1-p \geq \frac{k-1}{k}$, so using the first part (switch $k$ and $m$) yields 
    $$\mathbb{P}\left(R_n(1-p,m,k)\rightarrow \infty\right) = 1$$ 
    Therefore, we get that $\mathbb{P}\left(R_n(p,k,m)\rightarrow 0\right) = 1$ as desired.
\end{itemize}
\end{proof}

\begin{proof}[proof of \Cref{main}]
Immediately follows from \Cref{first} and \Cref{second}.
\end{proof}

\begin{corollary}
If $k\geq 3$ then $R_n\left(\frac{1}{2},k,k\right)$ goes to $0$ with probability $\frac{1}{2}$ or to $\infty$ with probability $\frac{1}{2}$
\end{corollary}

Notice that this corollary excludes the smallest value $k = 2$, where for $p = \frac{1}{2}$ it's still unknown whether the sequence of resistances converges (in the broad sense).

\begin{question*}
What is the probability that $R_n\left(\frac{1}{2},2,2\right)\rightarrow \infty$?
\end{question*}

The following result by Hambly and Jordan on the latter case shows that the rate of growth or decay is sub-exponential.
\begin{theorem*}[Hambly , Jordan \cite{series-parallel}] 
$\lim_{n\rightarrow \infty} \frac{\log_2(R_n(\frac{1}{2},2,2))}{n} \stackrel{\text{a.s.}}{=} 0$
\end{theorem*}

\subsection{Generalizations}

We can use the same methods described for even more general models where we replace an edge with a serial connection of $k_i$ edges with probability $p_i$ or a parallel connection of $m_j$ edges with probability $q_j$ where $\sum_{i=1}^n p_i + \sum_{j=1}^mq_j = 1$.

\section{Triangle stacking model}\label{triangle stacking}

\subsection{The model}

Assume $Y$ is a random variable supported on $\mathbb{N}$. We consider the following cumulative model where the graph $\mathcal{G}$ consists of $k$ parallel paths of length $2$ that connect $a$ and $z$, with probability $\mathbb{P}\left(Y=k\right)$. Denote $\widehat{G}_n:=\widehat{G}_n(\mathcal{G}),\widehat{G}_\infty:=\widehat{G}_\infty(\mathcal{G})$, and similarly for the resistance distance. One can see that $\widehat{G}_{n+1}$ is made by taking each edge of $\widehat{G}_n$ that was created at the $n$-th iteration and "stacking" $k$ triangles on it with probability $\mathbb P\left(Y=k\right)$ independently for all of those edges -- hence the model's name. In this section, we prove two general results about this model.

\begin{lemma}\label{general_bound}
If $\mathbb{P}(Y=1)>\frac{1}{2}$ then $\mathbb{P}\left(\widehat{R}_\infty >0\right)>0$.
\end{lemma}

\begin{proof}
This is a direct corollary of \Cref{bridges} since $B(\mathcal{G})$ is $2$ with probability 
$\mathbb{P}(Y=1)$ and $0$ otherwise.
\end{proof}

\begin{lemma} \label[lemma]{greater_than_one}
    If $2\le Y$ almost surely, then $\widehat{R}_\infty = 0$ almost surely.
\end{lemma}

\begin{proof}
If $Y=2$ almost surely, then the model is a deterministic graph, and the effective resistance can be easily calculated to be $\widehat{R}_n \stackrel{a.s.}{=} \frac{1}{n+1}$, so 
$\widehat{R}_\infty \stackrel{a.s.}{=} 0$.
\\
If $Y>2$ with positive probability, then recall that $\widehat{R}_n$ is bounded by the effective resistance of each of its layers from \Cref{parbound}. Let's observe the layers of this process. We know that $\widehat{R}_n\leq R_i$ for all $1\leq i\leq n$, so by \Cref{exponential_bound_resistance_conductance}, if $\mathbb{E}\left[R_1\right]<1$ then $\mathbb{E}\left[R_n\right]$ decays exponentially. Therefore, $\mathbb{E}\left[\widehat{R}_n\right]$ also decays exponentially.
\newline As we said before, $G_n$ is a replacement model, where we replace every edge with a parallel connection of $k$ paths of length $2$, with probability $\mathbb{P}(Y = k)$. In our case, we have
$$\mathbb{E}\left[R_1\right]=\sum_{k=2}^\infty \frac{2}{k}\cdot \mathbb{P}(Y = k) < 1$$ 
therefore, $\widehat{R}_n\rightarrow 0$ exponentially fast, and $\widehat{R}_\infty = 0$ almost surely.
\end{proof}

In the following section we'll present a formula for computing $\mathbb{P}\left(\widehat{R}_\infty >0\right)$ as an argmax of a simple polynomial.

\subsection{The general argument}

The methods presented here appear implicitly in \cite{linial2016phase}.
Recall that $Y$ is the distribution of the number of triangles, we define a variable $X$ such that $Y+1$ will be its \textit{size bias} which means:
$$\forall k\in supp(X):\mathbb{P}(Y+1=k)=\frac{\mathbb{P}(X=k)\cdot k}{\mathbb{E}[X]}$$
It's simple to show that for the case of distributions supported on $\mathbb{N}$ this "inverse size bias" always exists. By definition, we get $\frac{\mathbb{P}(Y+1=k)}{k}\cdot \mathbb{E}[X]=\mathbb{P}(X=k)$. Then, summing on $k$ yields $ \mathbb{E}[X]\cdot \sum_{k=1}^\infty\frac{\mathbb{P}(Y+1=k)}{k}=1$, but it's easy to see that $\sum_{k=1}^\infty\frac{\mathbb{P}(Y+1=k)}{k}$ converges. Hence, the distribution of $X$ is as follows
$$\mathbb{P}(X=k) = \frac{\mathbb{P}(Y+1=k)}{k}\cdot \frac{1}{\sum_{k=1}^\infty \frac{\mathbb{P}(Y+1=k)}{k}}$$
and it is a legal distribution, as we explained. We now present an important known fact about general size bias.

\begin{fact}\label[fact]{size-bias}
If $X^\ast$ is the size bias of $X$ then we have $$\mathbb{E}[Xf(X)]=\mathbb{E}[X]\cdot \mathbb{E}[f(X^\ast)]$$
for every Borel function $f:supp(X)\rightarrow \mathbb{R}_+$
\end{fact}
More information on size bias, as well as (some of) its applications, can be found in \cite{arratia2019size}.

Consider the following process where at the first stage we stack $X$ triangles and for all subsequent stages we continue as usual with our $Y$ distribution of triangles. Denote this sequence of resistances as $\widehat{R}_{n,X}$ and its limit as $\widehat{R}_X$, also denote $p_Y=\mathbb{P}(\widehat{R}_\infty > 0),p_X=\mathbb{P}(\widehat{R}_X > 0)$. Notice that by construction, $\widehat{R}_{n+1,X}$ can be written as the resistance of a parallel connection of an edge with resistance $1$, and $X$ paths of length $2$, such that the resistance of every edge in the paths is an i.i.d copy $\widehat{R}_{n,Y}$ (which represents the $n$ subsequent stages).

\begin{lemma}\label[lemma]{value}
With the notation above:
$$\mathbb{E}\left[\widehat{R}_X\right]=\mathbb{E}\left[(2p_Y-p_Y^2)^X\right]-\mathbb{E}[X]\cdot\left(\frac{1}{3}p_Y^3+p_Y^2(1-p_Y)\right)$$
\end{lemma}

\begin{proof}
As mentioned, we can write
$$\forall n:\mathbb{E}\left[\widehat{R}_{n+1,X}\right]=\mathbb{E}\left[\frac{1}{1+\sum_{i=1}^X\frac{1}{s_{n,i}}}\right]$$
where $s_{n,i} = \widehat{R}^{(i)}_{n,Y,1}+\widehat{R}^{(i)}_{n,Y,2}$ is the resistance of the $i$-th path which consists of two i.i.d copies of $\widehat{R}_{n,Y}$. We take $n\rightarrow \infty$ to get that the expectation of $\widehat{R}_X$ is as follows

\begin{equation}\label{expectation R_X} 
\mathbb{E}\left[\widehat{R}_X\right]=\mathbb{E}\left[\mathbf{1}_A\cdot \frac{1}{1+\sum_{i=1}^X\frac{1}{s_i}}\right]
\end{equation}
where $s_i=\widehat{R}^{(i)}_{\infty,1}+\widehat{R}^{(i)}_{\infty,2}$ is the sum of two i.i.d copies of $\widehat{R}_\infty$, because by definition, $\lim_{n\rightarrow\infty} \widehat{R}_{n,Y}$ distributes like $\widehat{R}_\infty$ and $A$ is the event that this is indeed defined, which means
$$A=\{\forall 1\leq i\leq X:s_i\neq 0\}$$
because if some $s_i$ is $0$ then by definition of effective resistance, $\widehat{R}_X$ will also be $0$. We can see that the probability of $A$ is:
$$\mathbb{P}(A)=\mathbb{E}\left[(1-(1-p_Y)^2)^X\right]=\mathbb{E}\left[(2p_Y-p_Y^2)^X\right]=p_X$$
since this is just the probability for every triangle to have positive resistance.
Continuing with \eqref{expectation R_X} we get:

\begin{align*}
\mathbb{E}\left[\widehat{R}_X\right]&=\mathbb{E}\left[\mathbf{1}_A\cdot\left(1-\frac{\sum_{i=1}^X\frac{1}{s_i}}{1+\sum_{i=1}^X\frac{1}{s_i}}\right)\right]=\mathbb{P}(A)-\mathbb{E}\left[\mathbf{1}_A\cdot\frac{\sum_{i=1}^X\frac{1}{s_i}}{1+\sum_{i=1}^X\frac{1}{s_i}}\right]\\&=\mathbb{E}\left[(2p_Y-p_Y^2)^X\right]-\mathbb{E}\left[\mathbf{1}_A\cdot\sum_{j=1}^X \frac{\frac{1}{s_j}}{1+\frac{1}{s_j}+\sum_{1\leq i\leq X,i\neq j}\frac{1}{s_i}}\right]
\end{align*}
\\
We wish to evaluate 
$\mathbb{E}\left[\mathbf{1}_A\cdot\sum_{j=1}^X \frac{\frac{1}{s_j}}{1+\frac{1}{s_j}+\sum_{1\leq i\leq X,i\neq j}\frac{1}{s_i}}\right]$. 
Firstly, using symmetry and repeated expectation conditioning on $X$, we obtain:
$$\mathbb{E}\left[\mathbf{1}_A\cdot\sum_{j=1}^X \frac{\frac{1}{s_j}}{1+\frac{1}{s_j}+\sum_{1\leq i\leq X,i\neq j}\frac{1}{s_i}}\right]=\mathbb{E}\left[X \cdot \mathbf{1}_B \cdot \frac{\frac{1}{s}}{1+\frac{1}{s}+\sum_{i=1}^{X-1}\frac{1}{s_i}}\right]$$
where $s$ is independent of all $s_i$ and distributes the same, and $B = \left\{s,s_1,\dots,s_{X-1}\neq 0\right\}$. Now apply \Cref{size-bias} for the (Borel) function 
$f(x):= \mathbb{E}\left[\mathbf{1}_{B_x}\cdot\frac{\frac{1}{s}}{1+\frac{1}{s}+\sum_{i=1}^{x-1}\frac{1}{s_i}} \right]$ where 
$B_x=\left\{s,s_1,\dots,s_{x-1}\neq 0\right\}$ to get:

\begin{align*}
\mathbb{E}\left[X \cdot \mathbf{1}_B \cdot \frac{\frac{1}{s}}{1+\frac{1}{s}+\sum_{i=1}^{X-1}\frac{1}{s_i}}\right]&=\mathbb{E}\left[X \cdot f(X)\right]=\mathbb{E}[X]\cdot \mathbb{E}\left[ f(Y+1)\right]\\&=\mathbb{E}[X]\cdot \mathbb{E}\left[\mathbf{1}_{B_{Y+1}}\cdot \frac{\frac{1}{s}}{1+\frac{1}{s}+\sum_{i=1}^Y\frac{1}{s_i}}\right]\\&=\mathbb{E}[X]\cdot \mathbb{E}\left[\mathbf{1}_{B_{Y+1}}\cdot \frac{1}{s+1+s\sum_{i=1}^Y\frac{1}{s_i}}\right]\\&=\mathbb{E}[X]\cdot \mathbb{E}\left[\mathbf{1}_{B_{Y+1}}\cdot \frac{1}{s\left(1+\sum_{i=1}^Y\frac{1}{s_i}\right)+1}\right]\\&=\mathbb{E}[X]\cdot \mathbb{E}\left[\mathbf{1}_{B_{Y+1}}\cdot \frac{\frac{1}{1+\sum_{i=1}^Y\frac{1}{s_i}}}{s+\frac{1}{1+\sum_{i=1}^Y\frac{1}{s_i}}}\right]
\end{align*}
\\
Denote $\widehat{R}_{\infty,1} =  \frac{1}{1+\sum_{i=1}^Y\frac{1}{s_i}}$, and $s = \widehat{R}_{\infty,2}+\widehat{R}_{\infty,3}$. Notice that $\widehat{R}_{\infty,i}$ all distribute like $\widehat{R}_\infty$ by definition, and that they are all independent since $s,s_1,\dots,s_Y$ are independent. Substituting this yields

\begin{equation}\label{similar}
    \mathbb{E}[X]\cdot \mathbb{E}\left[\mathbf{1}_{B_{Y+1}}\cdot \frac{\frac{1}{1+\sum_{i=1}^Y\frac{1}{s_i}}}{s+\frac{1}{1+\sum_{i=1}^Y\frac{1}{s_i}}}\right] = \mathbb{E}[X]\cdot \mathbb{E}\left[\mathbf{1}_{B_{Y+1}}\cdot \frac{\widehat{R}_\infty^{(1)}}{\widehat{R}_\infty^{(1)}+\widehat{R}_\infty^{(2)}+\widehat{R}_\infty^{(3)}}\right]
\end{equation}
\\
We are left with evaluating $\mathbb{E}\left[\mathbf{1}_{B_{Y+1}}\cdot \frac{\widehat{R}_\infty^{(1)}}{\widehat{R}_\infty^{(1)}+\widehat{R}_\infty^{(2)}+\widehat{R}_\infty^{(3)}}\right]$. The event $B_{Y+1}$ is equivalent to $\widehat{R}_\infty^{(1)}$ being positive, and that at least one of $\widehat{R}_\infty^{(2)},\widehat{R}_\infty^{(3)}$ is positive. With probability $p_Y^3$ they are all positive, and the conditional expectation on this event is $\frac{1}{3}$ from symmetry.
With probability $2p_Y^2\left(1-p_Y\right)$, $\widehat{R}_\infty^{(1)}$ and exactly one of $\widehat{R}_\infty^{(2)},\widehat{R}_\infty^{(3)}$ are positive, and the conditional expectation on this event is $\frac{1}{2}$, again from symmetry. Therefore, get that
$$\mathbb{E}\left[\mathbf{1}_{B_{Y+1}}\cdot \frac{\widehat{R}_\infty^{(1)}}{\widehat{R}_\infty^{(1)}+\widehat{R}_\infty^{(2)}+\widehat{R}_\infty^{(3)}}\right] = \frac{1}{3}p_Y^3+p_Y^2(1-p_Y)$$
which means

$$\mathbb{E}\left[\mathbf{1}_A\cdot\sum_{j=1}^X \frac{\frac{1}{s_j}}{1+\frac{1}{s_j}+\sum_{1\leq i\leq X,i\neq j}\frac{1}{s_i}}\right]=\mathbb{E}[X]\cdot \left(\frac{1}{3}p_Y^3+p_Y^2(1-p_Y)\right)$$
Thus, we conclude that
$$\mathbb{E}[\widehat{R}_X]=\mathbb{E}\left[(2p_Y-p_Y^2)^X\right]-\mathbb{E}[X]\cdot\left(\frac{1}{3}p_Y^3+p_Y^2(1-p_Y)\right)$$
\end{proof}

\begin{lemma}\label[lemma]{maximum}
For every $a\in [0,1]$ we have:
$$\mathbb{E}\left[\widehat{R}_X\right]\geq \mathbb{E}[(2a-a^2)^X]-\mathbb{E}[X]\cdot\left(\frac{1}{3}a^3+a^2(1-a)\right)=:f_X(a)$$
\end{lemma}

\begin{proof}
Let $a\in[0,1]$. Without loss of generality, assume that it maximizes $f_X(a)$, meaning $f'_X(a)=0$ (if $a\neq 0,1$), so 
\begin{equation}\label{extreme_point}
    \mathbb{E}\left[\left(2a-a^2\right)^Y\right] = a
\end{equation}
and if $a$ is $0$ or $1$ then this equation is satisfied anyway.
Given $t\in[0,1]$ and $n\in \mathbb{N}$, we describe a variation of the model described at the beginning of this subsection.  We go up to level $n$ and endow all edges of the final layer with independent $\text{Ber}(t)$ resistances (the other edges have resistance $1$ as usual). Denote the effective resistance of this process as $\widehat{R}_{n,X}(t)$ if we start with $X$ and $\widehat{R}_n(t)$ if we start with $Y$. Notice that the monotonicity principle implies $\widehat{R}_{n,X}(t)\leq \widehat{R}_{n,X}$ for all $t\in [0,1]$. Notice that we have the following identity.
\begin{claim} For all $n$,
    $$\mathbb{P}\left(\widehat{R}_n(a) > 0\right) = a$$
\end{claim}

\begin{proof}
    Denote $\mathbb{P}\left(\widehat{R}_n(a) > 0\right) = p$. Using the law of total probability, we have 
    $$\mathbb{P}\left(\widehat{R}_{n+1}(a) > 0\right) = \mathbb{E}\left[\left(2p-p^2\right)^Y\right]$$
    Hence induction proves this result.
\end{proof}

An important observation is that $\widehat{R}_{n+1}(a)\leq_{st} \widehat{R}_n(a)$.  Consider the following coupling -- construct the first $n+1$ layers, then take the first $n$ layers and assign each edge of the $n$-th layer a value of $1$ if the copy of $Y$ triangles parallel to it from the $n+1$-th layer has a positive resistance, and $0$ otherwise.
Equation \eqref{extreme_point} says that the probability that each such copy will have a positive resistance is $a$ (and independently across this layer), hence this is indeed a coupling of the desired variables. Under this coupling, we get that $\widehat{R}_n(a)=0$ iff $\widehat{R}_{n+1}(a)=0$, and on any other event it's easy to see that the inequality holds by the monotonicity principle. 
Applying the same steps as in the previous lemma up to \eqref{similar}, we get

\begin{equation}\label{start}
    \mathbb{E}\left[\widehat{R}_{n+1,X}(a)\right]=\mathbb{E}\left[(2a-a^2)^X\right]-\mathbb{E}[X]\cdot \mathbb{E}\left[\frac{\widehat{R}_{n+1}(a)\cdot \mathbf{1}_A}{\widehat{R}_{n+1}(a)+\widehat{R}_{n,1}(a)+\widehat{R}_{n,2}(a)}\right]
\end{equation}
\\
where $A = \left\{\widehat{R}_{n+1}(a) > 0\right\} \bigcap \left\{\widehat{R}_{n,1}(a)+\widehat{R}_{n,2}(a)>0\right\}$.
\\
The function $f(x) = \frac{x}{x+t}$ is increasing for $x\geq 0$, so using the fact that 
$\widehat{R}_{n+1}(a)\leq \widehat{R}_n(a)$ yields

$$\mathbb{E}\left[\frac{\widehat{R}_{n+1}(a)\cdot \mathbf{1}_A}{\widehat{R}_{n+1}(a)+\widehat{R}_{n,1}(a)+\widehat{R}_{n,2}(a)}\right]\leq \mathbb{E}\left[\frac{\widehat{R}_n(a)\cdot \mathbf{1}_A}{\widehat{R}_n(a)+\widehat{R}_{n,1}(a)+\widehat{R}_{n,2}(a)}\right]$$

Denote $A' = \left\{\widehat{R}_n(a) > 0\right\} \bigcap \left\{\widehat{R}_{n,1}(a)+\widehat{R}_{n,2}(a)>0\right\}$, then clearly $A\subseteq A'$. Since all expressions are non negative, we get

$$\mathbb{E}\left[\frac{\widehat{R}_n(a)\cdot \mathbf{1}_A}{\widehat{R}_n(a)+\widehat{R}_{n,1}(a)+\widehat{R}_{n,2}(a)}\right]\leq \mathbb{E}\left[\frac{\widehat{R}_n(a)\cdot \mathbf{1}_{A'}}{\widehat{R}_n(a)+\widehat{R}_{n,1}(a)+\widehat{R}_{n,2}(a)}\right]$$

then, we can use the same symmetry argument as in the previous lemma to obtain

$$\mathbb{E}\left[\frac{\widehat{R}_n(a)\cdot \mathbf{1}_{A'}}{\widehat{R}_n(a)+\widehat{R}_{n,1}(a)+\widehat{R}_{n,2}(a)}\right]=\frac{1}{3}\cdot a^3+a^2(1-a)$$

Thus, 
$\mathbb{E}\left[\frac{\widehat{R}_{n+1}(a)\cdot \mathbf{1}_A}{\widehat{R}_{n+1}(a)+\widehat{R}_{n,1}(a)+\widehat{R}_{n,2}(a)}\right]\leq \frac{1}{3}\cdot a^3+a^2(1-a)$. 
Finally, substituting this into \eqref{start} gives

$$\mathbb{E}\left[\widehat{R}_{n+1,X}(a)\right]\geq \mathbb{E}\left[(2a-a^2)^X\right]-\mathbb{E}[X]\cdot\left(\frac{1}{3}\cdot a^3+a^2(1-a)\right)$$

so

$$\mathbb{E}\left[{\widehat{R}_{n+1,X}}\right]\geq \mathbb{E}\left[(2a-a^2)^X\right]-\mathbb{E}[X]\cdot\left(\frac{1}{3}a^3+a^2(1-a)\right)$$

taking the limit $n\rightarrow\infty$ yields

$$\mathbb{E}\left[\widehat{R}_X\right]\geq \mathbb{E}\left[(2a-a^2)^X\right]-\mathbb{E}[X]\cdot\left(\frac{1}{3}a^3+a^2(1-a)\right)$$

as desired
\end{proof}

We now combine $\Cref{maximum}$ and $\Cref{value}$ to get our main result.

\begin{corollary*}[\Cref{argmax}]
With the notations above, for a general triangle distribution $Y$, $p_Y$ maximizes the value of $f_X$.
\end{corollary*}

Since $p_Y$ maximizes $f_X$ then $f_X'(p_Y) = 0$. A nice observation is that $f_X'(p_Y) = 0$ is the recursive equation for $p_Y$ which is derived by using the recursive construction of the cumulative model, like the recursive equation described in $\Cref{analog}$ using the law of total probability.
\\
One can see that $f_X(0) = 0$ and $f_X(1) = 1-\frac{\mathbb{E}[X]}{3}$, which yields the following result.
\begin{corollary}\label[corollary]{expectation_threshold}
    If $\mathbb{E}[X] < 3$ then $\widehat{R}_\infty > 0$ with positive probability, and if $\mathbb{E}[X] > 3$ then 
    $\widehat{R}_\infty = 0$ with positive probability.
\end{corollary}

\subsection{Two Valued Distributions}

In this section, we're interested in the case where $Y$ has only two possible values. The case where these two values are both greater than one is covered by \Cref{greater_than_one}.

Now we focus on the case that $\text{supp}(Y) = \{1,k\}$ for some $k\geq 2$. Denote the probability of a single triangle as $\mathbb{P}(Y = 1) = p$. According to $\Cref{conductance}$, we know that if 
$\mathbb{E}\left[C_1\right] < 1$ then $\widehat{R}_\infty >0$ almost surely. We can calculate the expectation and get
$$\mathbb{E}\left[\frac{1}{R_1}\right]=\sum_{k=1}^\infty \frac{k}{2}\cdot \mathbb{P}(Y = k) = \frac{\mathbb{E}[Y]}{2}$$
\\
meaning if $\mathbb{E}[Y] < 2$ then $\widehat{R}_\infty > 0$ almost surely.
Consider the case $k = 2$. From the above we can see that if $p>0$ then $\mathbb{E}[Y] = p + 2(1-p) < 2$, hence $\widehat{R}_\infty > 0$ almost surely. The case $p=0$ is covered by \Cref{greater_than_one} which shows that $\widehat{R}_\infty = 0$ almost surely in this case. Denote the effective resistance for the triangle distribution described above as $\widehat{R}_\infty^{(p,k)}$. Hence, for $k=2$ we have:

$$\mathbb{P}\left(\widehat{R}_\infty^{(p,2)}> 0\right)= 
\begin{cases}
    0 \quad p\leq 0\\
    1 \quad p > 0\\
\end{cases}$$
In this section, we prove the following result.

\begin{theorem}\label[theorem]{all k's}
This has two parts
\begin{enumerate}
\item If $k \leq 5$ then 
$$\mathbb{P}\left(\widehat{R}_\infty^{(p,k)}> 0\right)= \begin{cases}
    0 \quad p\leq p_c(k)\\
    1 \quad p > p_c(k)\\
\end{cases}$$
where $p_c(k) = \frac{2k-4}{3k-3}$, meaning there's a $0-1$ law for all values of $p$ and the critical point is $p_c(k)$.
    
\item If $k\geq 6$ then there is some $p$ such that 
$\mathbb{P}\left(\widehat{R}_\infty^{(p,k)}> 0\right) \in (0,1)$, which means there is no $0-1$ law that holds for all $p$.
\end{enumerate}
\end{theorem}

We first handle the case of $k \leq 5$ which is divided into two parts, in the first part we show that there is a $0-1$ law for all $p$ and find the critical $p$ values.
\begin{lemma} \label[lemma]{zero_one_law}
Let $k\leq 5$, then for all $p$ we have $\mathbb{P}\left(\widehat{R}_\infty^{(p,k)} > 0\right)\in \{0,1\}$ with critical $p$ values as follows:

$$p_c(k)=\frac{2k-4}{3k-3} =
\begin{cases}
\frac{1}{3},k=3\\
\frac{4}{9},k=4\\
\frac{1}{2},k=5
\end{cases}$$ 
\end{lemma}

To understand the choice of $p_c(k)$, assume that there's a $0-1$ law for all $p$. We know that $f_X(0)=0$ and $f_X(1) = 1-\frac{\mathbb{E}[X]}{3}$, so $\mathbb{P}\left(\widehat{R}_\infty^{(p,k)} > 0\right)$ will be $1$ if 
$\mathbb{E}[X] < 3$ and $0$ if $\mathbb{E}[X] >3$ by \Cref{argmax}. This means that the critical $p$ is the one for which 
$\mathbb{E}[X] = 3$, which can be calculated to be $p = \frac{2k-4}{3k-3}$. The calculation appears in the appendix.

\begin{proof}[proof of \Cref{zero_one_law}]
We have

$$X=\begin{cases}
    2 , \ \text{with probability $q$} \\
    k+1, \ \text{with probability $1-q$}
\end{cases} \qquad
Y=\begin{cases}
    1, \ \text{with probability $p$} \\
    k, \ \text{with probability $1-p$}
\end{cases}$$
\\
We can see that
$$p = \frac{2q}{2q+(k+1)(1-q)} \implies q = \frac{p(k+1)}{2+p(k-1)}$$
so:
$$f_X(a) = \frac{p(k+1)}{2+p(k-1)}\cdot (2a-a^2)^2+\frac{2-2p}{2+p(k-1)}\cdot(2a-a^2)^{k+1}-\frac{2(k+1)}{2+p(k-1)}\cdot\left(a^2-\frac{2a^3}{3}\right)$$
which means we have to check $\argmax_{a\in[0,1]}g_p$ for:
$$g_p(a) =p(k+1)\cdot (2a-a^2)^2+(2-2p)\cdot(2a-a^2)^{k+1}-2(k+1)\cdot\left(a^2-\frac{2a^3}{3}\right)$$

\begin{claim}\label[claim]{appendix1}
    For $p=p_c(k)$, the function $g_p$ is strictly negative in $(0,1)$ and $g_p(0)=g_p(1)=0$
\end{claim}

The proof of the claim above appears in the Appendix. Let's consider $$\frac{\partial g_p(a)}{\partial p}= (k+1)\cdot\left(2a-a^2\right)^2-2\left(2a-a^2\right)^{k+1}$$ 
This is a positive and strictly increasing function of $a$ in $[0,1]$, which means that $g_p(a)$ increases in $p$ for every $a$ and that if $a_1>a_2$ then $g_p(a_1)-g_p(a_2)$ strictly increases in $p$. As we said, we have $g_{p_c(k)}(1)\geq g_{p_c(k)}(a)$ for all $a\in[0,1]$ and therefore, for all $p > p_c(k)$ we have $g_p(1) > g_p(a)$ for all $a\in [0,1)$ so $\argmax_{a\in [0,1]}g_p(a) = 1$. On the other hand, we also know that $g_{p_c(k)}(0) \geq g_{p_c(k)}(a)$ for all $a\in [0,1]$ so for $p < p_c(k)$ we have that $g_p(0) > g_p(a)$ for all $a\in (0,1]$ and therefore $\argmax_{a\in [0,1]}g_p(a) = 0$, so 
$$\mathbb{P}_p\left(\widehat{R}_\infty^{(p,k)} > 0\right)=\argmax_{a\in [0,1]}(g_p)=\begin{cases}
   0, p < p_c(k)\\
   1, p > p_c(k)
\end{cases}$$
which means the critical $p$ value is indeed $p_c(k)$ as desired.
\end{proof}

Notice that we couldn't calculate the desired probability at the critical value $p_c$, since there are at least two $a$'s that maximize $f_X(a)$, although we know that it must be $0$ or $1$. For the second part, we find the probability at the critical $p$ values.

\begin{lemma}
Let $k\leq 5$  and let $p_c(k)$ be as in \Cref{zero_one_law}
then $\mathbb{P}\left(\widehat{R}_\infty^{\left(p_c(k),k\right)} > 0\right) = 0$.
\end{lemma}

\begin{proof}
Let $k \leq 5$ and denote $p_c = p_c(k)$. From \Cref{value} we know that $\mathbb{E}\left[\widehat{R}_X\right] = f_X(p_Y)$. We proved that for $p = p_c$ we have $f_X(a) \leq 0$ for all $a\in[0,1]$, hence $\mathbb{E}\left[\widehat{R}_X\right] \leq 0$. This means $\widehat{R}_X = 0$ almost surely, hence $\widehat{R}_\infty^{(p_c,k)} = 0$ almost surely, as desired.   
\end{proof}

Now, for the second case of \Cref{all k's}, we show that a $0-1$ law doesn't hold for all $p$ if $k \geq  6$.

\begin{lemma}
If $k\geq 6$ then there exists some $p$ such that $\mathbb{P}\left(\widehat{R}^{(p,k)}_\infty > 0\right) \in (0,1)$.
\end{lemma}

\begin{proof}
Notice that $\frac{2k-4}{3k-3} > \frac{1}{2}$ since $k\geq 6$. Let $\frac{1}{2} < p < \frac{2k-4}{3k-3}$. Recall that $\mathbb{E}[X] > 3$ for $p<\frac{2k-4}{3k-3}$, and therefore $\mathbb{P}\left(\widehat{R}_\infty^{(p,k)} = 0\right) > 0$ due to \Cref{expectation_threshold}. On the other hand $p>\frac{1}{2}$, so by \Cref{general_bound} we get $\mathbb{P}\left(\widehat{R}_\infty^{(p,k)} > 0\right) > 0$, hence the result follows.
\end{proof}

\subsection*{Acknowledgments}
This research is supported by the Israel Science Foundation grants no. 1695/20, 3191/25 and 3464/24.
\newline \textbf{Statement on AI use:}
We used ChatGPT (OpenAI) to review selected proofs, refine the wording in the exposition and find typos. This review helped us identify an error in an earlier proof of \Cref{maximum}, which we subsequently corrected.

\appendix
\setcounter{secnumdepth}{0}
\section{Appendix}

The appendix contains two parts: the calculation of $p_c(k)$ and a proof of \Cref{appendix1}.

\subsection*{Calculating $p_c(k)$ for $k\leq 5$}

Recall we have the distributions $X$ and $Y$ as follows
$$X=\begin{cases}
    2 , \ \text{with probability $q$} \\
    k+1, \ \text{with probability $1-q$}
\end{cases} \qquad
Y=\begin{cases}
    1, \ \text{with probability $p$} \\
    k, \ \text{with probability $1-p$}
\end{cases}$$
where $q = \frac{p(k+1)}{2+p(k-1)}$, hence $\mathbb{E}[X] = \frac{2q}{p} = \frac{2(k+1)}{2+p(k-1)}$\footnote{Defined for $p = 0$ as well}. We wish to find $p$ for which $\mathbb{E}[X]=3$:
$$\mathbb{E}[X] = \frac{2(k+1)}{2+p(k-1)}=3\implies 6+3p(k-1) = 2k+2 \implies p = \frac{2k-4}{3k-3}=:p_c(k)$$
as desired.

\subsubsection*{Proof of \Cref{appendix1}}

\begin{proof}
Recall that $p=p_c(k) = \frac{2k-4}{3k-3}$. Denote 
$$g(a):=g_{p_c(k)}(a) =p(k+1)\cdot (2a-a^2)^2+(2-2p)\cdot(2a-a^2)^{k+1}-2(k+1)\cdot\left(a^2-\frac{2a^3}{3}\right)$$
Firstly, recall that $f_X(0) = 0$ and $f_X(1) = 1-\frac{\mathbb{E}[X]}{3}$, so as we said, $f_X(0)=f_X(1)=0$, hence $g(0)=g(1)=0$. We wish to find extrema
$$g'(a) = (2-2a)\cdot \left(2p(k+1)\cdot(2a-a^2)+(2-2p)\cdot(k+1)\cdot\left(2a-a^2\right)^k-2a(k+1)\right)$$
Let $a_0 \in (0,1)$ be an extrema point of $g$, meaning $g'(a_0) = 0$, since $a_0\neq 1$ then it must satisfy
$$2p(k+1)\cdot(2a_0-a_0^2)+(2-2p)\cdot(k+1)\cdot\left(2a_0-a_0^2\right)^k-2a_0(k+1)=0$$
meaning 
$$(2-2p)\cdot\left(2a_0-a_0^2\right)^{k+1} = 2a_0\cdot\left(2a_0-a_0^2\right)-2p\left(2a_0-a_0^2\right)^2$$
Using this to calculate $g(a_0)$ yields

\begin{align*}
g(a_0) &= p(k+1)\cdot (2a_0-a_0^2)^2+2a_0\cdot\left(2a_0-a_0^2\right)-2p\left(2a_0-a_0^2\right)^2-2(k+1)\cdot\left(a_0^2-\frac{2a_0^3}{3}\right)\\&= p(k-1)\left(2a_0-a_0^2\right)^2 + 2a_0\left(2a_0-a_0^2\right) - 2(k+1)\left(a_0^2 - \frac{2a_0^3}{3}\right)\\&= p(k-1)a_0^4 - \left(4p(k-1)+2-\frac{4(k+1)}{3}\right)a_0^3+\left(4p(k-1)+4-2(k+1)\right)a_0^2 \\& = a_0^2\left(p(k-1)a_0^2 - \left(4p(k-1)+2-\frac{4(k+1)}{3}\right)a_0+\left(4p(k-1)+4-2(k+1)\right)\right)
\end{align*}
\\
Consider the function 
$$h(x):= p(k-1)x^2 - \left(4p(k-1)+2-\frac{4(k+1)}{3}\right)x+\left(4p(k-1)+4-2(k+1)\right)$$
so that $g(a_0) = a_0^2 \cdot h(a_0)$. We can calculate its values at $0$ and $1$ as follows
\begin{align*}
    h(0) &= 4p(k-1)+4-2(k+1) \\&= 4(k-1)\cdot \frac{2k-4}{3k-3}+4-2(k+1) \\&= \frac{4}{3}(2k-4)-2k+2 = \frac{2k-10}{3}
\\
    h(1) &= p(k-1) - \left(4p(k-1)+2-\frac{4(k+1)}{3}\right)+\left(4p(k-1)+4-2(k+1)\right) \\&= \frac{2k-4}{3k-3}\cdot (k-1)-2+\frac{4(k+1)}{3}+4-2(k+1) \\&= \frac{2k-4}{3}-2k+\frac{4k+4}{3} = 0
\end{align*}
\\
Note that $\frac{2k-10}{3}\leq 0$ since $k\leq 5$, so we get that $h$ is a convex parabola and $h(0),h(1) \leq 0$, which means $h(x) < 0 $ for all $x\in (0,1)$. In particular, $h(a_0) < 0$, therefore, $g(a_0) = a_0^2 \cdot h(a_0) < 0$. We deduce that every extrema point $a_0 \in (0,1)$ of $g$ must satisfy $g(a_0) < 0$, hence $g(a) < 0$ for all $a\in (0,1)$ as desired.
\end{proof}

\newpage

\bibliography{Bib}
\bibliographystyle{plain}
\end{document}